\documentclass[a4paper,11pt,reqno]{amsart}
\usepackage{amsmath,amssymb,amsfonts}
\usepackage[a4paper,textwidth=16.5cm,textheight=23.9cm,centering]{geometry}
\usepackage{microtype}
\usepackage{booktabs}
\usepackage{xcolor}
\definecolor{refblue}{RGB}{24,60,112}
\definecolor{refgreen}{RGB}{0,92,75}
\usepackage[colorlinks=true,linkcolor=refblue,citecolor=refgreen,urlcolor=refblue,
 pdftitle={Sharp Hardy constants on arbitrary domains and Davies' conjecture},
 pdfauthor={Nurgissa Yessirkegenov}]{hyperref}
\numberwithin{equation}{section}
\theoremstyle{plain}
\newtheorem{thm}{Theorem}[section]
\newtheorem{prop}[thm]{Proposition}
\newtheorem{cor}[thm]{Corollary}
\newtheorem{lem}[thm]{Lemma}
\theoremstyle{definition}
\newtheorem{rem}[thm]{Remark}
\newcommand{\Rn}{\mathbb R^n}
\newcommand{\eps}{\varepsilon}
\newcommand{\Hw}{H_{\mathrm w}}
\newcommand{\dx}{\,\mathrm{d}x}
\newcommand{\Om}{\Omega}
\newcommand{\supp}{\operatorname{supp}}
\newcommand{\dist}{\operatorname{dist}}
\newcommand{\doi}[1]{\href{https://doi.org/#1}{doi: \nolinkurl{#1}}}
\newcommand{\R}{\mathbb R}
\newcommand{\capo}{\operatorname{Cap}_{1,p}}
\newcommand{\Hwp}{H_{\mathrm w,p}}
\newcommand{\dd}{\,\mathrm{d}}
\newcommand{\npt}{P_{n,p}}
\newcommand{\Ctest}{C_c^\infty}
\allowdisplaybreaks[1]
\begin{document}
\title[Sharp Hardy constants on arbitrary domains]
{Sharp Hardy constants on arbitrary domains\\and Davies' conjecture}
\author[N. Yessirkegenov]{Nurgissa Yessirkegenov}
\address{Nurgissa Yessirkegenov\endgraf
 KIMEP University, Almaty, Kazakhstan\endgraf
 {\it E-mail address:} {\rm nurgissa.yessirkegenov@gmail.com}}
\begin{abstract}
Let $\Om\subsetneq\Rn$, $n\ge2$, be a domain and let $d$ denote the
distance to its boundary. For real numbers $\lambda$ and $\beta$
consider the inequality
\[
 \int_\Om|\nabla u|^2\dx+\beta\int_\Om |u|^2\dx
 \ge\lambda\int_\Om |u/d|^2\dx\qquad\text{for all }u\in\Ctest(\Om).
\]
Davies \cite{D95} conjectured that on a bounded domain it can hold for
some $\beta$ only if $\lambda\le1/4$. We give a direct proof of this
conjecture. On arbitrary domains, without any regularity of the boundary,
we prove the sharp bound $\lambda\le\max\{1/4,(n-2)^2/4\}$, even if only
functions $u$ supported near one boundary point are used. If the inequality holds with some $\lambda>1/4$ and some $\beta$
for all $u$ supported in a ball meeting $\Om$, then the complement of
$\Om$ has zero Sobolev $2$-capacity in that ball.

For the corresponding $L^p$ inequality, $1<p<\infty$, the sharp bound is
$(\max\{p-1,n-p\}/p)^p$. When $n>2p-1$ we characterize equality and prove
a uniform gap below this value. The half-space constant
$c_p=((p-1)/p)^p$ is an upper bound on all bounded and exterior domains if
$p\ge2-1/(2(n-1))$, but not near $p=1$. In every dimension we construct
bounded and exterior domains on which the inequality with $\beta=0$ holds
for some $\lambda>c_p$ whenever $1<p<1+\eps$, where $\eps>0$ is independent
of the dimension. The planar bounded example is the Koch snowflake. This
answers a question of Marcus, Mizel and Pinchover
\cite[p.~3245]{MMP} in the negative. Our results also answer related
questions of Avkhadiev \cite{A21}, Barbatis \cite[Problem~2]{Bar} and
Shafigullin \cite{Sh14}.
\end{abstract}
\maketitle

\section{Introduction}\label{sec:intro}

How large can the Hardy constant of a domain be? For a domain in $\Rn$
with distance $d$ to its boundary, this is the largest $\lambda$ such that
$\int|\nabla u|^2\ge\lambda\int|u/d|^2$ for all smooth functions $u$ with
compact support in the domain. It equals $1/4$ on a half-space and on every
convex domain, and a reentrant corner can lower it. Davies \cite{D95}
conjectured that on a bounded domain no boundary, however irregular, can
raise it.

The answer has two parts. In the quadratic case, Davies' conjecture is
true, and on an arbitrary domain the sharp upper bound is
$\max\{1/4,(n-2)^2/4\}$. The second value belongs to isolated points of
the complement and exceeds $1/4$ only for $n\ge4$. For the corresponding
$L^p$ inequality we find the sharp upper bound for every $p>1$, and here
the role of the half-space changes with $p$. Its constant remains an upper
bound on every bounded domain if $p\ge2-1/(2(n-1))$, but not if $p$ is
close to one. On the Koch snowflake the Hardy constant exceeds the
half-space value by an arbitrarily large factor as $p\downarrow1$. The proof
of this last fact uses a weighted estimate of Koskela and Lehrb\"ack
\cite[Corollary~1.5]{KL}.

The main step towards the upper bounds is local. In the range
$p\ge2-1/(2(n-1))$, a constant above the half-space value forces the
complement to have zero capacity, and the domain can then be compared with
punctured space. Several questions in the literature are versions of the
question above. We discuss them in Section~\ref{sec:related}.

Throughout, $n\ge2$, a domain is a nonempty connected open set, and
$\Om\subsetneq\Rn$ is a domain. We set $F=\Rn\setminus\Om$ and write
$d=\dist(\cdot,F)$ on $\Rn$. In $\Om$ this is the distance to
$\partial\Om$, and $|\nabla d|=1$ almost everywhere there. For an open
set $U$ we denote by $\Ctest(U)$ the space of real-valued smooth
functions with compact support in $U$ and call its elements test
functions, or tests. We write $B_r(y)$ for the open ball with center $y$
and radius $r$, and $a_+=\max\{a,0\}$ for $a\in\R$. The parameters
$\lambda$ and $\beta$ below are always real numbers.
We begin with the quadratic Hardy constant
\begin{equation}\label{strong}
 H(\Om)=\inf_{0\neq u\in C_c^\infty(\Om)}
 \frac{\displaystyle\int_\Om|\nabla u|^2\dx}
      {\displaystyle\int_\Om |u|^2/d^2\dx}.
\end{equation}
Following Davies \cite{D95,D99}, we also allow a lower order term.
We denote by $\Hw(\Om)$ the supremum of all $\lambda\geq0$ for which
there exists $\beta\geq0$, depending on $\lambda$ but not on $u$, such that
\begin{equation}\label{weak}
 \int_\Om|\nabla u|^2\dx+\beta\int_\Om |u|^2\dx
 \geq\lambda\int_\Om\frac{|u|^2}{d^2}\dx\qquad
 \text{for all }u\in C_c^\infty(\Om).
\end{equation}
We call $H(\Om)$ and $\Hw(\Om)$ the strong and weak Hardy constants,
respectively. Thus $H(\Om)\le\Hw(\Om)$. For a bounded Euclidean domain with a regular boundary point,
for example one near which the boundary is smooth,
Davies \cite[Theorems~2.3 and~2.5]{D95} proved that
$\Hw(\Om)\le1/4$. The global form of Davies' conjecture asks
whether the same bound holds on every bounded domain, even when
there are no regular boundary points. See Davies \cite{D95},
Brezis and Marcus \cite[p.~219]{BM} and Robinson \cite[Remark~3.6]{R21}.

\subsection{The global and pointwise questions}
For $y\in\partial\Om$ the local Hardy constant $h(y)$ is the supremum of
all $\lambda\ge0$ for which there are $r>0$ and $\beta\ge0$ such that the
inequality in \eqref{weak} holds for all $u\in C_c^\infty(\Om\cap B_r(y))$.
Here $d$ is still the distance to $F$. In his review, Barbatis \cite[Problem~2]{Bar}
asks whether $h(y)$ is at most $1/4$ at every boundary point of every
bounded domain. He singles out the weaker question of whether
$H(\Om)\leq1/4$ for every bounded $\Om$. For bounded $\Om$, Davies'
localization formula \cite[Theorem~2.3]{D95} gives
\[
 H(\Om)\leq\Hw(\Om)=\min_{y\in\partial\Om}h(y).
\]
Thus for the global bound it suffices to control the minimum.
An upper bound at every point makes a stronger assertion.

\begin{thm}[Global bound on bounded domains]\label{main}
Let $\Om\subset\Rn$ be a bounded domain. If \eqref{weak} holds for
some $\lambda,\beta\in\mathbb R$, then $\lambda\leq1/4$. In particular,
\begin{equation}\label{bound}
 H(\Om)\leq\Hw(\Om)\leq\frac14.
\end{equation}
The bound is sharp for both constants.
\end{thm}

This proves the global form of Davies' conjecture. The estimate
\eqref{bound} is already implicit in the spectral estimate of Colbois, Girouard and Iversen
\cite[Theorem~3.1]{CGI}. We give the deduction
by dilating inner parallel sets in Remark~\ref{spectral}. Our direct
proof also works locally, where a new issue arises. Restricting the
test functions to a ball $B$ leaves the distance $d$ unchanged. Replacing
$\Om$ by $\Om\cap B$ in a global result would introduce an additional
boundary along the sphere and change the weight.

\subsection{Local removability and the sharp quadratic bound}
For a compact set $A\subset\Rn$ and $1<p<\infty$ let
\[
 \capo(A)=\inf\{\|v\|_{W^{1,p}(\Rn)}^p:
 v\in\Ctest(\Rn),\ v\ge1\text{ in a neighborhood of }A\}.
\]
We say that a set has zero capacity if each of its compact subsets
has zero capacity. Functions in $\Ctest(\Om)$ are identified with
their zero extensions.

\begin{thm}[Local removability]\label{removal}
Let $B$ be an open ball meeting $\Om$. Suppose that for some
$\lambda>1/4$ and some $\beta\in\R$ the inequality in \eqref{weak} holds
for all $u\in\Ctest(B\cap\Om)$, where $d$ is still the distance
to $F$. Then
\[
 \operatorname{Cap}_{1,2}(F\cap B)=0,\qquad
 \overline{\Ctest(B\cap\Om)}^{\,H^1(\Rn)}=H^1_0(B).
\]
In particular, if $\Hw(\Om)>1/4$, then $\operatorname{Cap}_{1,2}(F)=0$
and $\Ctest(\Om)$ is dense in $H^1(\Rn)$.
\end{thm}

Thus $h(y)\le1/4$ whenever $F$ has positive $2$-capacity in every
neighborhood of $y$. Globally, positive capacity of $F$ suffices for
$\Hw(\Om)\le1/4$, even if $F$ has measure zero. The next theorem
covers points where the capacity vanishes as well.

\begin{thm}[Sharp quadratic bounds]\label{arbitrary}
For every proper domain $\Om\subset\Rn$ and every $y\in\partial\Om$,
\begin{equation}\label{sharpall}
 H(\Om)\le\Hw(\Om)\le h(y)\le
 \max\left\{\frac14,\frac{(n-2)^2}{4}\right\}.
\end{equation}
The upper bound is sharp for all three constants. If $n\ge4$, then
\begin{align}
 H(\Om)=\frac{(n-2)^2}{4}
 &\quad\Longleftrightarrow\quad F\text{ consists of one point},\label{qstrong}\\
 \Hw(\Om)=\frac{(n-2)^2}{4}
 &\quad\Longleftrightarrow\quad F\text{ is uniformly separated},\label{qweak}\\
 h(y)=\frac{(n-2)^2}{4}
 &\quad\Longleftrightarrow\quad y\text{ is isolated in }F.\label{qlocal}
\end{align}
Here uniform separation means that $|y-z|\ge s$ for some $s>0$
and all distinct $y,z\in F$. In the case \eqref{qweak},
inequality \eqref{weak} holds with $\lambda=(n-2)^2/4$ and some $\beta$.
\end{thm}

This answers both questions in \cite[Problem~2]{Bar}. The pointwise
bound $1/4$ holds in dimensions two and three, even on unbounded
domains. In higher dimensions it already fails at the puncture of
$B_1(0)\setminus\{0\}$, by the classical point inequality and
concentration at the puncture (see \cite[Examples~1 and~3]{MMP}
and Remark~\ref{localization} below).

The three equality conditions differ. For example, removing a second point
from punctured space strictly decreases the strong constant when $n\ge4$, while the weak constant
is unchanged. Equality here concerns the value of the constant on
a domain. The existence of a minimizing function for the quotient
\eqref{strong} is a different question.

\subsection{Hardy constants for general exponents}\label{sec:p}
For $1<p<\infty$ put
\begin{equation}\label{strongp}
 H_p(\Om)=\inf_{0\ne u\in\Ctest(\Om)}
 \frac{\int_\Om|\nabla u|^p\dx}{\int_\Om |u/d|^p\dx},\qquad
 c_p=\left(\frac{p-1}{p}\right)^p,\qquad
 \npt=\left(\frac{(n-p)_+}{p}\right)^p .
\end{equation}
The weak constant $\Hwp(\Om)$ is the supremum of $\lambda\ge0$
for which there exists $\beta\ge0$, possibly depending on $\lambda$
but independent of $u$, such that
\begin{equation}\label{hardy}
 \lambda\int_\Om |u/d|^p\dx\le
 \int_\Om |\nabla u|^p\dx+\beta\int_\Om |u|^p\dx
 \qquad\text{for all }u\in\Ctest(\Om).
\end{equation}
Thus $H_2=H$ and $H_{\mathrm w,2}=\Hw$.
The constants $c_p$ and $\npt$ correspond respectively to a
half-space and, for $p<n$, to punctured space. We set $\npt=0$
when $p\ge n$ for convenience. For $p>n$ the point Hardy constant is $((p-n)/p)^p$,
which is strictly smaller than $c_p$ since $n\ge2$.

For $y\in\partial\Om$, define $h_p(y)$ as the supremum of all
$\lambda\ge0$ for which there are $r>0$ and $\beta\ge0$ such that
\eqref{hardy} holds for all $u\in\Ctest(\Om\cap B_r(y))$. Thus $h_2(y)=h(y)$. Equivalently,
\begin{equation}\label{localquot}
 h_p(y)=\lim_{r\downarrow0}\inf_{0\ne u\in\Ctest(\Om\cap B_r(y))}
 \frac{\int_\Om|\nabla u|^p\dx}{\int_\Om |u/d|^p\dx}.
\end{equation}
Indeed the infima increase as $r$ decreases. If \eqref{hardy} holds
for all tests on a larger ball, then the quotient is at least $\lambda-\beta r^p$,
since $d\le r$ on the support of $u$. The reverse inequality follows by
taking $\beta=0$.

Marcus, Mizel and Pinchover \cite[p.~3245]{MMP} observed that the
point constant on punctured space can exceed $c_p$. They asked
whether $H_p(\Om)\le c_p$ holds on every bounded or exterior domain
without any boundary regularity assumption. Here an exterior domain
is the connected complement of the closure of a bounded domain.

\begin{thm}[Local removability and the half-space bound]\label{positive}
Let $p\ge p_n$, where $p_n=2-1/(2(n-1))$, and let $B$ be an open ball
meeting $\Om$. If for some $\lambda>c_p$ and some $\beta\ge0$ the
inequality \eqref{hardy} holds for all $u\in\Ctest(B\cap\Om)$, then $\capo(F\cap B)=0$. If $p<2$, also
$\operatorname{Cap}_{1,2}(F\cap B)=0$.
In particular, $\Hwp(\Om)>c_p$ forces $\capo(F)=0$, and also
$\operatorname{Cap}_{1,2}(F)=0$ when $p<2$.
Every bounded domain and every domain whose
complement has nonempty interior satisfy
\[
 H_p(\Om)\le\Hwp(\Om)\le c_p\qquad(p\ge p_n).
\]
\end{thm}

In particular, if $p\ge p_n$ and $\capo(F\cap B_r(y))>0$ for every
$r>0$, then $h_p(y)\le c_p$.
The half-space bound can fail at an isolated boundary point even in
this range. To account for this possibility we compare $c_p$ with
the point constant.

\begin{thm}[Sharp bounds and equality]\label{univ}
For every $1<p<\infty$ and $y\in\partial\Om$,
\begin{equation}\label{pbound}
 H_p(\Om)\le\Hwp(\Om)\le h_p(y)\le \max\{c_p,\npt\}.
\end{equation}
The bound is sharp for all three constants. If $n>2p-1$, then
\begin{align}
 H_p(\Om)=\npt
 &\quad\Longleftrightarrow\quad F\text{ consists of one point},\label{rigid}\\
 \Hwp(\Om)=\npt
 &\quad\Longleftrightarrow\quad F\text{ is uniformly separated},\label{weakrigid}\\
 h_p(y)=\npt
 &\quad\Longleftrightarrow\quad y\text{ is isolated in }F.\label{localrigid}
\end{align}
In the case \eqref{weakrigid}, inequality \eqref{hardy} holds with
$\lambda=\npt$ and some $\beta$. For $n>2p-1$ there exists $\sigma_{n,p}>0$ such
that each of the three constants in \eqref{rigid}--\eqref{localrigid}
is at most $\npt-\sigma_{n,p}$ whenever its corresponding geometric
condition fails.
\end{thm}

Theorems~\ref{removal} and~\ref{arbitrary} correspond to $p=2$ in
Theorems~\ref{positive} and~\ref{univ}. We give a direct $L^2$ proof
of removability and the pointwise bound. The equality cases and the
uniform gap are proved together for all exponents.

Theorems~\ref{removal} and~\ref{positive} need the inequality only on a
single ball and assume no regularity at any point. For $1<p<p_n$ the
same implication holds above the larger threshold $2^{2-p}/p^p$
(Proposition~\ref{removability}). The examples below rule out $c_p$ as
a general removability threshold near one.

Concentration at a puncture is classical
\cite[Examples~1 and~3]{MMP}. The converse in \eqref{localrigid}
and the uniform gap require control at nonisolated points. We choose
scales at which two distinct points of the complement persist in the
limit. This also explains why the three equality conditions differ.
The condition $n>2p-1$ is equivalent to $\npt>c_p$.
If $n\le2p-1$, balls and half-spaces
already attain the universal bound by the classical convex-domain
inequality \cite{MMP,MS}. When $n>2p-1$, a second point in the complement
precludes equality for the strong constant. For the weak constant
the obstruction is the presence of pairs of distinct points at
arbitrarily small distances.

\subsection{The endpoint and counterexamples}
Let $H_1(\Om)\ge0$ denote the largest coefficient in
\begin{equation}\label{endpointineq}
 H_1(\Om)\int_\Om |v|/d\dx\le\int_\Om|\nabla v|\dx
 \qquad(v\in\Ctest(\Om)).
\end{equation}
We write $a(p)\sim b(p)$ if $a(p)/b(p)\to1$ in the indicated limit.
The next theorem characterizes the domains on which the half-space
bound holds for every exponent.

\begin{thm}[The endpoint criterion]\label{endpoint}
For every proper domain $\Om\subsetneq\Rn$,
\begin{equation}\label{rightlimit}
 \lim_{p\downarrow1}H_p(\Om)=H_1(\Om).
\end{equation}
The following conditions are equivalent.
\begin{enumerate}
\item For some $q>1$ and some finite $A>0$,
\begin{equation}\label{critweight}
 \int_\Om \frac{|g|^q}{d}\dx
 \le A\int_\Om d^{q-1}|\nabla g|^q\dx
 \qquad(g\in\Ctest(\Om)).
\end{equation}
\item $H_1(\Om)>0$.
\item $H_p(\Om)>c_p$ for some $p>1$.
\end{enumerate}
If these conditions hold, then \eqref{critweight} holds for every
$q>1$ with a constant depending on $q$, and
\[
 \frac{H_p(\Om)}{c_p}\sim\frac{H_1(\Om)}{p-1}\longrightarrow\infty
 \qquad(p\downarrow1).
\]
\end{thm}

In particular, the strong bound $H_p(\Om)\le c_p$ holds for all $p>1$
on a fixed domain if and only if $H_1(\Om)=0$. The next theorem
gives a bounded planar domain with positive endpoint constant.

\begin{thm}[The Koch snowflake]\label{neg}
Let $K\subset\R^2$ be the bounded domain enclosed by the classical Koch
snowflake curve. Then
\[
 \lim_{p\downarrow1}H_p(K)=H_1(K)>0,
 \qquad
 \frac{H_p(K)}{c_p}\sim\frac{H_1(K)}{p-1}\longrightarrow\infty
 \quad(p\downarrow1).
\]
In particular, $H_p(K)>c_p$ for every $p>1$ sufficiently close to one.
\end{thm}

Robinson \cite[Remark~3.6]{R21} suggested that the Koch snowflake
might violate Davies' quadratic bound. Theorem~\ref{arbitrary}
rules this out at every boundary point, while Theorem~\ref{neg}
shows how large the violation can be near $p=1$.

The following consequence answers the question of Marcus, Mizel and
Pinchover \cite[p.~3245]{MMP} in both classes of domains.

\begin{cor}[Bounded and exterior domains in every dimension]\label{examples}
For each $n\ge2$ one can choose a bounded domain $\Om_n$ and an
exterior domain $D_n$ in $\Rn$, with $\Om_2=K$, so that
\[
 \inf_{n\ge2}\min\{H_1(\Om_n),H_1(D_n)\}>0.
\]
For these fixed domains,
\[
 \lim_{p\downarrow1}\inf_{n\ge2}
 \frac{\min\{H_p(\Om_n),H_p(D_n)\}}{c_p}=+\infty.
\]
In particular, there exists $\eps>0$ such that
$\min\{H_p(\Om_n),H_p(D_n)\}>c_p$ for every $n\ge2$ and
every $1<p<1+\eps$.
\end{cor}

Table~\ref{tab} summarizes the bounds. For each $n$, it remains to
determine the exact range of exponents
for which $H_p(\Om)\le c_p$ on every bounded domain in $\Rn$.

\begin{table}[htbp]
\centering
\caption{Hardy bounds and the hypotheses they require}\label{tab}
\small
\begin{tabular}{@{}llll@{}}
\toprule
Setting & Exponents & Conclusion & Reference\\
\midrule
Every boundary point & $p=2$ & $h(y)\le\max\{1/4,(n-2)^2/4\}$ & Theorem~\ref{arbitrary}\\
Every boundary point & $p>1$ & $h_p(y)\le\max\{c_p,\npt\}$ & Theorem~\ref{univ}\\
$\capo(F\cap B)>0$ & $p\ge p_n$ & $\lambda\le c_p$ for tests in $B\cap\Om$ & Theorem~\ref{positive}\\
$\capo(F\cap B)>0$ & $1<p<p_n$ & $\lambda\le 2^{2-p}/p^p$ for tests in $B\cap\Om$ & Proposition~\ref{removability}\\
$H_1(\Om)=0$ & $p>1$ & $H_p(\Om)\le c_p$ & Theorem~\ref{endpoint}\\
Some bounded and exterior domains & $1<p<1+\eps$ & $H_p(\Om)>c_p$ & Corollary~\ref{examples}\\
\bottomrule
\end{tabular}
\end{table}

\subsection{Ideas of the proofs}
\emph{The quadratic case.}
The relation between Hardy inequalities and boundary decay of functions
in the domain of the Dirichlet Laplacian was developed by Davies
\cite{D93,D99,D00}. In particular, the use of a regularized negative
power of the distance as a multiplier goes back to these estimates.
The value $1/4$ enters our proof twice, first through the
multiplier $(d+\delta)^{-1/2}$ and then through a multiplier which
vanishes at the boundary. Here and below $\delta>0$ is a regularization
parameter which finally tends to zero.

On a bounded domain we start with the Dirichlet solution of $-\Delta G=f$ for a
smooth compactly supported source $f$ of integral one. If \eqref{weak}
were valid with $\lambda>1/4$, the first boundary decay estimates would give
\[
 \int_\Om\frac{G^2}{d^3}\dx<\infty,\qquad
 \int_\Om\frac{|\nabla G|^2}{d}\dx<\infty.
\]
The additional step is to apply the same argument to the first
derivatives of $G$. These need not have zero boundary values. The second
estimate above allows us to use the truncated multiplier
\[
 \left(\sqrt{\frac{d}{d+\delta}}-\eps\right)_+,\qquad 0<\eps<1,
\]
and then remove the truncation for fixed $\delta$. This yields
$\nabla G/d\in L^2(\Om)$. Testing the equation with a cutoff that
rises from zero to one in $\{t<d<2t\}$ gives an integral equal to
one, whereas the last estimate forces it to tend to zero. This
argument uses neither boundary traces of $\nabla G$ nor an estimate
of the volume of the strip. With a spatial cutoff the same estimates
permit extension across $F$ inside a ball.

\smallskip
\noindent\emph{Local deformations and the range below two.}
For $p\ge2$ we maximize a linear functional minus the $p$-energy
on the closure of $\Ctest(B\cap\Om)$ in $W^{1,p}(\Rn)$. If the
coefficient exceeds $c_p$, cutting off a maximizer in a strip
of width $t$ costs $o(t)$ in energy. On the whole space one could
then simply translate the cutoff function. Inside a ball we use flows
which translate a smaller ball and fix a neighborhood of the outer
sphere. The resulting estimate on the dual space implies that the
closure is invariant under these flows and hence equals $W^{1,p}_0(B)$.
Below two the multiplier inequality loses the sharp coefficient.
We return to the linear Dirichlet problem and improve a weighted
estimate for $|\nabla G|^q$, with an exponent $1<q<p$, in finitely many
steps.

\smallskip
\noindent\emph{The endpoint.}
The limit $H_p(\Om)\to H_1(\Om)$ as $p\downarrow1$ follows by
extending the argument of Barbatis and Lamberti
\cite[Theorem~2 and Lemma~3]{BL} to $p=1$. The key step in the
criterion is to recover the $L^1$ inequality from a single weighted
inequality \eqref{critweight}. If $H_1(\Om)>0$, then
$H_p(\Om)/c_p\sim H_1(\Om)/(p-1)$ as $p\downarrow1$.
For the Koch snowflake we prove positivity by combining a weighted
estimate of Koskela and Lehrb\"ack \cite[Corollary~1.5]{KL} with averaging on balls of radius $d/2$ and the
coarea formula (Theorem~\ref{neg}).

We rotate a translated snowflake about an axis, choosing the radius
so that the endpoint constant stays bounded away from zero as the
dimension increases. Inversion about an interior point gives the
exterior examples.

\subsection{Related work}\label{sec:related}
\emph{Arbitrary domains.}
For $n\ge4$ the point Hardy inequality on punctured space forces
any universal upper bound to be at least $(n-2)^2/4$. Shafigullin
\cite[Introduction]{Sh14} therefore proposed in 2014 a refined Davies
conjecture for the strong constant. In his reciprocal convention it
states that the infimum over all proper domains is $4$ for $n=2,3$ and
$4/(n-2)^2$ for $n\ge4$. Theorem~\ref{arbitrary} proves this in every
dimension. It also shows that for $n\ge4$ punctured space is the only
extremal domain up to translation. Allowing a lower order term leaves
the infimum unchanged but enlarges the class of extremal domains.
For $n\ge4$ Shafigullin's estimate \cite[Theorem~3.2.2]{Sh14},
\cite[Theorem~2.1]{Sh} and the sharp value read, in our normalization,
\[
 \sup_{\Om\subsetneq\Rn} H(\Om)
 \le \frac{5(8+n(n+1)\pi^2)}{2\pi^2},
 \qquad
 \sup_{\Om\subsetneq\Rn} H(\Om)
 =\max\left\{\frac14,\frac{(n-2)^2}{4}\right\}.
\]
His estimate gives the correct order of growth in $n$, with leading
coefficient $5/2$ in place of $1/4$. For $n=2,3$, where a ball realizes
the supremum, he gave separate bounds
\cite[Theorems~3.1.1 and~3.2.1]{Sh14}. For general $p$ and for weighted
inequalities see \cite[Theorems~3.3.1 and~3.3.2]{Sh14} and
\cite[Theorem~1]{Sh16}, where the case $s=p$ gives an upper bound for
$H_p$ of the correct order as $n\to\infty$. Theorem~\ref{univ} gives
the exact supremum for each $n,p$ and for all three constants.

\smallskip
\noindent\emph{Problems of Avkhadiev.}
Avkhadiev \cite{A17} recorded the bound $1/4$ without boundary
regularity as an open problem in dimensions two and three. Problem~1
of his 2021 survey \cite{A21} asks for this bound on every proper planar
domain, see also \cite[Eq.~(14)]{AKN}. Problem~8 asks for the bound
$((n-2)/p)^p$ on every proper domain in $\Rn$, $n\ge3$, $p\ge1$, for the
quotient with numerator $\int_\Om d^{p-2}|\nabla u|^p\dx$ and
denominator $\int_\Om d^{-2}|u|^p\dx$. It refers to Shafigullin's work
on the quadratic case \cite{Sh}. Both problems are repeated in
\cite[Chapter~6, Problem~1 and Problem~8, p.~103]{A25} and
\cite[Chapter~7, pp.~294 and~308]{A26}. The latter still records that
only the bound $1$ is known for arbitrary planar domains, and that
$1/4$ is unproved even for simply connected ones \cite[p.~295]{A26}.
Theorem~\ref{arbitrary} answers Problem~1 and the quadratic case of
Problem~8, even for the weak constant. It also covers unbounded domains,
where the spectral argument of Remark~\ref{spectral} does not apply.
For other exponents the weight matters, and we answer Problem~8 only in
part. Corollary~\ref{avcor} proves its bound for $1\le p\le(n+1)/2$ and a
sharp planar analogue for $1\le p\le2$. Remark~\ref{avweight} discusses the
remaining exponents, which stay open in general, and related problems. Problem~11 of \cite{A21} asserts
that certain weighted constants vanish on every bounded domain.
Theorem~\ref{neg} gives a counterexample, see Remark~\ref{problem11}.

\smallskip
\noindent\emph{Conditions on the boundary.}
Regularity at a single boundary point can suffice for the half-space
bound. The local comparison arguments in \cite{D95,MMP} explain why a
smooth boundary patch gives the one-dimensional upper bound even when
the rest of the domain is irregular. Marcus, Mizel and Pinchover
\cite[Theorem~5 and the remark on p.~3245]{MMP} obtained
$H_p(\Om)\le c_p$ if at some $y\in\partial\Om$ there are a hyperplane
$\Pi$ through $y$ and an interior normal segment ending at $y$, with
\[
 |d(x)-\dist(x,\Pi)|=o(|x-y|)\qquad(x\to y,\ x\in\Om).
\]
Avkhadiev and Shafigullin \cite[Theorem~1]{AS14} prove the bound
$H_p\le c_p$ under a condition at one boundary point which they call
$S$-regularity, by taking $s=p$ in their weighted inequality. These geometric
hypotheses can yield the smaller of the two model constants when
$n>2p-1$. If instead $\Om$ contains spherical shells
$\{r<|x-y|<R\}$, where $y\in\partial\Om$ and $0<r<R$, with $R/r$
arbitrarily large, then the rescaling argument of Avkhadiev \cite[Theorem~1]{A19},
\cite[Theorem~3.2, pp.~95--97]{A26} gives
$H_p(\Om)\le(|n-p|/p)^p$, see Remark~\ref{avweight}.
Theorem~\ref{univ} needs no condition on $\Om$ and no regularity at the
prescribed point. It also treats the weak and local constants, the
equality cases and the uniform gap.

\smallskip
\noindent\emph{Values and attainment.}
For convex domains the inequality with coefficient $1/4$ follows, for
example, from the superharmonicity of the distance function.
For the sharp constant in convex domains and improvements of the
inequality see \cite{MS,BM,HHL,BFT}. The geometric results of
Avkhadiev \cite{A14} also give nonconvex domains with $H(\Om)=1/4$.
On smooth bounded domains the weak constant is $1/4$, whereas the
strong constant may be strictly smaller. On bounded $C^2$ domains,
strict inequality $H(\Om)<1/4$ characterizes attainment of the infimum
in \eqref{strong} in $H_0^1(\Om)$, see \cite{MMP,BM}. For the corresponding
$L^p$ theory under weaker smoothness assumptions we refer to
Lamberti and Pinchover \cite{LP}. Das, Pinchover and Devyver \cite{DPD}
characterized attainment by a spectral gap for weighted $L^p$ inequalities
on $C^{1,\gamma}$ domains with compact boundary.
In the plane, Davies' analysis of sectors \cite{D95} shows how a
reentrant corner can lower the constant. Barbatis and Tertikas
\cite{BT} determined the constant for nonconvex quadrilaterals.
A different question is to obtain a positive lower bound uniform over
all simply connected proper planar domains. Ancona \cite{An} proved
$H(\Om)\geq1/16$ in this class.

\smallskip
\noindent\emph{Rough boundaries.}
For a rough boundary even the admissibility of the usual powers of $d$
requires attention. For example, suppose $\Om$ is bounded and
$\int_\Om d^{-1+2\sigma}\dx<\infty$ for some $\sigma>0$. Testing
with $(d^{1/2+\sigma}-t^{1/2+\sigma})_+$ by interior mollification
with $t>0$ and letting $t\downarrow0$ gives $H(\Om)\leq(1/2+\sigma)^2$.
The required integrals need not be finite for arbitrarily small
$\sigma>0$. Robinson \cite[Propositions~2.1 and~3.4 and Corollary~3.5]{R21}
relates the weak constant to the boundary dimension. Suppose that
the unweighted boundary Hardy inequality holds and that the
boundary has an Ahlfors point of dimension $\vartheta\ne n-2$ in the sense
of that paper. In our normalization the corollary gives
$\Hw(\Om)\le (\vartheta-n+2)^2/4$. For $\vartheta=n-1$ this is $1/4$.
For the Koch snowflake, discussed in \cite[Remark~3.6]{R21},
substitution of $n=2$ and $\vartheta=\log4/\log3$ into the corollary gives
$(\log4/\log3)^2/4>1/4$. Theorem~\ref{main} gives
$\Hw(\Om)\leq1/4$ also in this case, without determining the exact
value of $H(\Om)$.

\medskip
\noindent\textit{Organization of the paper.}
Section~\ref{sec:proof} gives the direct quadratic proof on bounded
domains. Section~\ref{sec:unbounded} proves local removability and
the pointwise quadratic bound. Sections~\ref{sec:translation}
and~\ref{sec:sub} treat removability above and below two, respectively.
Section~\ref{sec:extrema} proves the sharp bounds, classifies equality
and establishes the uniform gap. Section~\ref{sec:snow} proves the
endpoint criterion and constructs the examples. Appendix~\ref{app:plane}
contains the auxiliary planar argument used only for equality when
$1<p<3/2$.

\section{The quadratic inequality and boundary decay}\label{sec:proof}

\noindent\emph{Conventions.}
We write $\|\cdot\|_p$ for the $L^p$ norm, $p'=p/(p-1)$, $\mathbf1_E$ for
the indicator function of a set $E$, and $B'\Subset B$ if $B'$ is an open
set whose closure is a compact subset of $B$. The letter $C$ denotes a
finite positive constant which may change from line to line and does not
depend on the regularization parameters in use. Passing to absolute
values and approximating in the interior shows that complex test
functions give the same constants as real ones. Several papers cited here use reciprocal constants. For example, the
optimal constant in \cite[(1)]{D99} is $\Hw(\Om)^{-1/2}$ in our notation.

\smallskip

Let $B$ be an open ball meeting $\Om$ or let $B=\Rn$, and let $D$
be a connected component of $B\cap\Om$. Assume that the inequality in
\eqref{weak} holds for all $u\in\Ctest(D)$ with some $\lambda>1/4$ and
some $\beta\in\R$. We may increase $\beta$ to make it nonnegative.
We always use the original distance $d=\dist(\cdot,F)$. By density
and Fatou's lemma the inequality extends to $H^1_0(D)$.

Two observations justify the local tests used below. First,
$\partial D\cap B\subset F$. Indeed, any point of $\partial D\cap B$
in $\Om$ would have a connected neighborhood in $B\cap\Om$ meeting
$D$ and hence contained in $D$. Thus $D\cap A\cap\{d\ge t\}$ is compact
in $D$ for every compact $A\subset B$ and $t>0$. Second, a Lipschitz
function compactly supported in $D$ can be mollified inside a fixed
compact subset of $D$. The approximations converge in $W^{1,p}$
for $1\le p<\infty$, and every power of $d$ is bounded on that
subset. We use this interior mollification throughout.

Suppose that $-\Delta v=f$ in $D$. Testing this equation with $\psi^2 v$
and expanding gives
\begin{equation}\label{identity}
 \int_D|\nabla(\psi v)|^2\dx
 =\int_D v^2|\nabla\psi|^2\dx+\int_D fv\psi^2\dx.
\end{equation}
For $v\in H_0^1(D)$ and $f\in L^2(D)$ this holds for every
$\psi\in W^{1,\infty}(D)$, since multiplication by $\psi$ preserves
$H_0^1(D)$. For an interior solution $v\in H^1_{\rm loc}(D)$ with
$f\in L^2_{\rm loc}(D)$ it holds for every compactly supported
Lipschitz multiplier in $D$, by interior approximation.

\begin{lem}[Boundary decay]\label{decay}
Under the above assumptions, let $G\in H^1_0(D)$ solve $-\Delta G=f$,
where $f\in H^1(D)$. For every $\chi\in\Ctest(B)$ with $0\le\chi\le1$ we have
\begin{equation}\label{firstest}
 \int_D\chi^2\frac{G^2}{d^3}\dx<\infty,\qquad
 \int_D\chi^2\frac{|\nabla G|^2}{d}\dx<\infty,
\end{equation}
and
\begin{equation}\label{secondest}
 \int_D\chi^2\frac{|\nabla G|^2}{d^2}\dx<\infty .
\end{equation}
When $B=\Rn$ one may also take $\chi=1$.
\end{lem}

\begin{proof}[Proof of Lemma~\ref{decay}]
The first estimates localize the boundary decay argument of Davies
\cite{D93}. For the corresponding estimates on bounded domains see
\cite[Theorem~3.2]{CGI} with $\alpha=1/2$.
Fix $\kappa>0$ such that $(1+\kappa)/4<\lambda$. For locally Lipschitz $w$
we use twice the estimate
\begin{equation}\label{productcut}
 |\nabla(\chi w)|^2\le (1+\kappa)\chi^2|\nabla w|^2+
 (1+\kappa^{-1})w^2|\nabla\chi|^2 .
\end{equation}
First let $w=(d+\delta)^{-1/2}$ with $\delta>0$. Since
$|\nabla w|\le w/(2d)$, applying \eqref{weak} to $\chi wG$ and
using \eqref{identity} and \eqref{productcut} gives
\begin{equation}\label{firsthardy}
 \left(\lambda-\frac{1+\kappa}{4}\right)
 \int_D\chi^2\frac{G^2w^2}{d^2}\dx
 \le \int_D\big((1+\kappa^{-1})|\nabla\chi|^2G^2+
       \chi^2(|fG|+\beta G^2)\big)w^2\dx\le C .
\end{equation}
Indeed $w^2\le1/d$ and $G/d\in L^2(D)$ by \eqref{weak}.
Thus $\|G\nabla(\chi w)\|_2$ is bounded independently of $\delta$.
By \eqref{identity} so is $\|\nabla(\chi wG)\|_2$, and subtraction
bounds $\|\chi w\nabla G\|_2$. Monotone convergence gives \eqref{firstest}.

\smallskip
\noindent\emph{The estimate for the derivatives.}
Interior $H^2$ regularity gives $G_i:=\partial_iG\in H^1_{\rm loc}(D)$ and
$-\Delta G_i=\partial_i f$ in distributions. For each compactly supported
Lipschitz function $\psi$ in $D$, apply \eqref{weak} to $\psi G_i$
and use \eqref{identity} with $v=G_i$. Summing over $i$ gives
\begin{align}
 \lambda\int_D\frac{\psi^2|\nabla G|^2}{d^2}\dx
 &\leq\int_D|\nabla G|^2|\nabla\psi|^2\dx
       +\int_D\psi^2\nabla G\cdot\nabla f\dx
       +\beta\int_D\psi^2|\nabla G|^2\dx. \label{derid}
\end{align}
No boundary condition on $G_i$ has been used.

For $\delta>0$ and $0<\eps<1$ put
\begin{equation}\label{cutoff}
 \psi_\eps=\left(\sqrt{\frac{d}{d+\delta}}-\eps\right)_+ .
\end{equation}
This function vanishes for $d\leq\delta\eps^2/(1-\eps^2)$.
It is Lipschitz, since the derivative of the scalar function of $d$
is bounded on the remaining interval for fixed $\eps,\delta$. The
chain rule gives, almost everywhere,
\begin{equation}\label{cutoffder}
 |\nabla\psi_\eps|^2
 \leq\frac{\delta^2}{4d(d+\delta)^3}
 \leq\frac{1}{4d(d+\delta)}.
\end{equation}

Use $\psi=\chi\psi_\eps$ in \eqref{derid}. This multiplier
is supported away from $F$ and $\partial D\cap B\subset F$, so it
has compact support in $D$ when $\chi\in\Ctest(B)$. For $B=\Rn$ and
$\chi=1$, use an additional cutoff $\zeta(x/R)$ with $R\ge1$, where
$\zeta\in\Ctest(\Rn)$ equals one on the unit ball. At fixed
$\eps,\delta$ the multipliers and their gradients are uniformly
bounded for $R\ge1$ and vanish on a fixed neighborhood of $F$.
Dominated convergence applies as $R\to\infty$ since
$\nabla G,\nabla f\in L^2(D)$.

By \eqref{productcut} and \eqref{cutoffder},
\begin{equation}\label{crucial}
 \lambda\int_D\frac{\chi^2\psi_\eps^2|\nabla G|^2}{d^2}\dx
 \le\frac{1+\kappa}{4}\int_D\frac{\chi^2|\nabla G|^2}{d(d+\delta)}\dx+C .
\end{equation}
Here $C$ is independent of $\eps,\delta$ since $\psi_\eps\le1$.
For fixed $\delta>0$ the last integral is finite by \eqref{firstest},
as $1/(d+\delta)\le1/\delta$. Letting $\eps\downarrow0$ by monotone
convergence and subtracting gives
\[
 \left(\lambda-\frac{1+\kappa}{4}\right)
 \int_D\frac{\chi^2|\nabla G|^2}{d(d+\delta)}\dx\le C.
\]
Now let $\delta\downarrow0$ to obtain \eqref{secondest}.
\end{proof}

For the rest of the paper put
\begin{equation}\label{stripcut}
 \eta_t=\min\{1,(d-t)_+/t\},\qquad t>0 .
\end{equation}
Then $\eta_t=0$ on $\{d\le t\}$, $\eta_t=1$ on $\{d\ge2t\}$ and
$|\nabla\eta_t|\le 2/d$ almost everywhere on the intervening strip.

\begin{proof}[Proof of Theorem~\ref{main}]
Suppose that \eqref{weak} holds with some $\lambda>1/4$ and some
$\beta\in\R$. Choose $f\in\Ctest(\Om)$ with $\int_\Om f\dx=1$. Since $\Om$ is
bounded, the Dirichlet Poincar\'e inequality and the Lax--Milgram theorem
give a unique $G\in H_0^1(\Om)$ satisfying
\begin{equation}\label{poisson}
 \int_\Om\nabla G\cdot\nabla\phi\dx=\int_\Om f\phi\dx
 \qquad\text{for all }\phi\in H_0^1(\Om).
\end{equation}
By \eqref{secondest} with $B=\Rn$ and $\chi=1$ and since $\Om$ is bounded,
\begin{equation}\label{lone}
 \int_\Om\frac{|\nabla G|}{d}\dx
 \leq|\Om|^{1/2}\left(\int_\Om\frac{|\nabla G|^2}{d^2}\dx\right)^{1/2}
 <\infty.
\end{equation}
Since $\Om$ is bounded, $\eta_t$ is Lipschitz and compactly supported
in $\Om$. For all sufficiently small
$t$ it is one on $\supp f$. Testing \eqref{poisson} with $\eta_t$
therefore gives
\[
 1=\int_\Om\nabla G\cdot\nabla\eta_t\dx
 \leq\frac1t\int_{\{t<d<2t\}}|\nabla G|\dx
 \leq2\int_{\{t<d<2t\}}\frac{|\nabla G|}{d}\dx .
\]
By \eqref{lone} the last integral tends to zero. This contradiction
proves \eqref{bound}. Sharpness follows by taking a ball, for which
$H(\Om)=1/4$.
\end{proof}

\begin{rem}[Relation to spectral stability]\label{spectral}
For an alternative deduction on a bounded domain, suppose
\eqref{weak} holds with $\lambda>1/4$ and take $\beta\ge0$ by
increasing it if necessary. Write $\Om_t=\{x\in\Om:d(x)>t\}$
for $t>0$ and denote the first Dirichlet eigenvalue of the Laplacian by
$\lambda_1$. Colbois, Girouard and Iversen \cite[Theorem~3.1]{CGI} give
\begin{equation}\label{spectralbound}
 0\leq\lambda_1(\Om_t)-\lambda_1(\Om)\leq C_\alpha t^{2\alpha},
 \qquad 0<\alpha<\sqrt\lambda ,
\end{equation}
for sufficiently small $t$, with a constant $C_\alpha$ independent of $t$.
In the notation of \cite[Definition~1.1]{CGI} we take $a=1/\lambda$ and
$b=\beta$, with $k=1$ and any positive $r_0$ smaller than the inradius of
$\Om$. This range of $\alpha$ is attributed there to Davies \cite{D93}, see
\cite[Section~3.3]{CGI}. We do not use the endpoint $\alpha=\sqrt\lambda$,
which rests on \cite[Theorem~13]{D00}, where $\lambda\le1/4$ is assumed
throughout.
If $\Om\subset B_R(0)$, then $(1+t/(2R))\Om_t\subset\Om$, since each
point of $\Om_t$ moves by at most $t/2$. By domain monotonicity and scaling,
\[
 \lambda_1(\Om_t)-\lambda_1(\Om)
 \geq\bigl((1+t/(2R))^2-1\bigr)\lambda_1(\Om)
 \geq (t/R)\lambda_1(\Om).
\]
For $\lambda>1/4$, taking $1/2<\alpha<\sqrt\lambda$ in
\eqref{spectralbound} gives a contradiction.
\end{rem}

\begin{rem}[Localization and the punctured ball]\label{localization}
For bounded $\Om$, Davies' localization formula \cite[Theorem~2.3]{D95} also holds
when $\Hw(\Om)=0$, that is, $h$ then vanishes at some boundary point.
Indeed, suppose $h(y)>0$ for every $y\in\partial\Om$. Since $\partial\Om$ is
compact, it is covered by finitely many balls on each of which the local
inequality holds with a positive coefficient. Let $\lambda>0$ be the
smallest of these coefficients. Complete the cover by an interior set where $d$ is bounded below. Let
$\beta_j\ge0$ be the coefficient of the lower order term on the $j$th set. For a smooth subordinate partition
$\sum_j\chi_j^2=1$, summing the local inequalities for $\chi_j u$
gives \eqref{weak} with
$\beta=\max_j\beta_j+\|\sum_j|\nabla\chi_j|^2\|_\infty$,
a contradiction.

The minimum need not describe the behavior at each boundary point.
For example, in $\Om=B_1(0)\setminus\{0\}$ one has
\[
 h(0)=\frac{(n-2)^2}{4},\qquad n\geq3.
\]
Indeed, $d(x)=|x|$ for $|x|<1/2$, so the lower bound follows from
the classical point Hardy inequality \cite[Section~3]{DFP}. Conversely, dilating any
$\phi\in C_c^\infty(\Rn\setminus\{0\})$ into an arbitrarily small
ball about the origin makes the $L^2$ term negligible in the quotient.
Sharpness of the point inequality gives the reverse bound. Thus the
pointwise assertion fails in this example for $n\geq4$.
\end{rem}

\section{Local removability and the pointwise question}\label{sec:unbounded}

We identify $W^{1,p}_0(B)$ with its image under zero extension.

\begin{lem}[Capacity criterion]\label{capcriterion}
Let $1<p<\infty$ and let $B$ be an open ball or $B=\Rn$. Then
$\capo(F\cap B)=0$ if and only if
$\Ctest(\Om\cap B)$ is dense in $W^{1,p}_0(B)$.
If $1<p<2$, zero $2$-capacity implies zero $p$-capacity.
\end{lem}
\begin{proof}[Proof of Lemma~\ref{capcriterion}]
If the capacity vanishes, let $\phi\in\Ctest(B)$ and choose
$\zeta_j\in\Ctest(\Rn)$, $j\ge1$, equal to one near $F\cap\supp\phi$
with $\zeta_j\to0$ in $W^{1,p}(\Rn)$. Such functions follow by
composing the capacity tests with a smooth truncation vanishing near
zero and equal to one on $[1,\infty)$. Then $(1-\zeta_j)\phi$
approximates $\phi$ as required. Conversely, for compact
$A\subset F\cap B$ approximate a smooth compactly supported function
in $B$ equal to one near $A$ by tests in $\Om\cap B$. Their
differences from the original function are capacity tests of norm
tending to zero.

For the last assertion, multiply the $2$-capacity tests for each
compact set by a fixed smooth compactly supported cutoff equal to
one near that set. H\"older's inequality on the support of the
cutoff gives convergence to zero in $W^{1,p}(\Rn)$.
\end{proof}

\begin{lem}[Extension across the complement]\label{extend}
Let $B$ be an open ball meeting $\Om$, let $D$ be a component of
$B\cap\Om$ and let $0\le f\in\Ctest(D)$ be nonzero,
extended by zero to $B$. Suppose
$G\in H^1_0(D)$ solves $-\Delta G=f$ and
\begin{equation}\label{localflux}
 \int_{D\cap A}\frac{|\nabla G|}{d}\dx<\infty
 \qquad\text{for every compact }A\subset B .
\end{equation}
Then the zero extension $\widetilde G$ solves $-\Delta\widetilde G=f$
in $B$ and has a smooth strictly positive representative there.
Moreover $\Ctest(D)$ is dense in $H^1_0(B)$ and
$\operatorname{Cap}_{1,2}(F\cap B)=0$.
\end{lem}
\begin{proof}[Proof of Lemma~\ref{extend}]
For $\xi\in\Ctest(B)$ the restriction of $\xi\eta_t$ to $D$ is
Lipschitz with compact support in $D$, since $\partial D\cap B\subset F$.
Use it as a test function. The error satisfies
\[
 \left|\int_D\xi\nabla G\cdot\nabla\eta_t\dx\right|
 \le2\|\xi\|_\infty
 \int_{D\cap\supp\xi\cap\{t<d<2t\}}\frac{|\nabla G|}{d}\dx
 \longrightarrow0
\]
by \eqref{localflux}. All other terms converge by domination.
The gradient of the zero extension is the zero extension of the
gradient, so the equation holds throughout $B$. Testing first in $D$
with the negative part gives $G\ge0$. Interior regularity and the
strong minimum principle now give $\widetilde G>0$ in $B$.

Take $G_j\in\Ctest(D)$ tending to $G$ in $H^1_0(D)$.
For $\phi\in\Ctest(B)$ the function $\phi/\widetilde G$ is
smooth and compactly supported in $B$. Thus
$(\phi/\widetilde G)G_j\in\Ctest(D)$ tends to $\phi$ in
$H^1(\Rn)$. Lemma~\ref{capcriterion} gives the capacity assertion.
\end{proof}

\begin{proof}[Proof of Theorem~\ref{removal}]
On a component $D$ of $B\cap\Om$ solve the Dirichlet problem
of Lemma~\ref{extend} with a nonnegative nonzero source in $\Ctest(D)$.
Since $D$ is bounded, a solution exists by the Poincar\'e inequality and
the Lax--Milgram theorem. For compact $A\subset B$ choose $\chi\in\Ctest(B)$ equal to one
near $A$ and between zero and one. By \eqref{secondest},
\[
 \int_{D\cap A}\frac{|\nabla G|}{d}\dx
 \le |D|^{1/2}\left(\int_D\chi^2\frac{|\nabla G|^2}{d^2}\dx\right)^{1/2}
 <\infty .
\]
Lemma~\ref{extend} proves the local result. For the global assertion
use arbitrarily large balls meeting $\Om$ and apply
Lemma~\ref{capcriterion} with $B=\Rn$.
\end{proof}

\begin{proof}[Proof of Theorem~\ref{arbitrary}, pointwise bound]
The first two inequalities in \eqref{sharpall} follow by restriction
of tests. If $h(y)>1/4$, fix $1/4<\lambda<h(y)$. There are $r>0$
and $\beta\ge0$ such that \eqref{weak} holds on
$\Ctest(\Om\cap B_r(y))$. For $\phi\in\Ctest(B_r(y))$ use
Theorem~\ref{removal} to approximate $\phi$ by these tests in
$H^1(\Rn)$ and pass to an almost everywhere convergent subsequence.
The set $F\cap B_r(y)$ has zero capacity and is therefore a null set.
Since $d(x)\le|x-y|$ in $\Om$, Fatou's lemma gives
\begin{equation}\label{point}
 \lambda\int_{\Rn}\frac{|\phi|^2}{|x-y|^2}\dx
 \le\int_{\Rn}|\nabla\phi|^2\dx+\beta\int_{\Rn}|\phi|^2\dx .
\end{equation}
For $n=2$ a test equal to one near $y$ gives a contradiction.
For $n\ge3$ take $\phi(x)=v((x-y)/\rho)$ with $\rho>0$ and $v\in\Ctest(\Rn)$.
For small $\rho$ it is supported in $B_r(y)$. Divide by $\rho^{n-2}$
and let $\rho\downarrow0$. The lower order term tends to zero, so
sharpness of the point inequality \cite[Section~3]{DFP} gives
$\lambda\le(n-2)^2/4$. Letting $\lambda\uparrow h(y)$ proves
\eqref{sharpall}. Balls and punctured spaces show sharpness.
The equality statements will follow in Section~\ref{sec:extrema}.
\end{proof}

\section{A variational proof of removability}\label{sec:translation}

A variational argument allows us to work directly with the solution
of a nonlinear equation. We first show that cutting it off in a strip
of width $t$ costs $o(t)$ in energy. This allows us to move the
cutoff solution by a distance of order $t$. For a local inequality
we use smooth flows that act as translations on small balls and
fix a neighborhood of the outer boundary.

Put
\[
 k_p=\begin{cases}2^{2-p}/p^p,&1<p<2,\\ c_p,&p\ge2.\end{cases}
\]
\begin{prop}[Local variational removability]\label{removability}
Let $B$ be an open ball meeting $\Om$ or $B=\Rn$, and set
$D=\Om\cap B$. Suppose \eqref{hardy} holds for all $u\in\Ctest(D)$
with the original distance $d$ to $F$ and with some $\lambda>k_p$ and
$\beta\ge0$.
Then $\capo(F\cap B)=0$.
\end{prop}
For $p\ge2$ this proves the removability assertion of
Theorem~\ref{positive}. For $1<p<2$ the threshold $k_p$ exceeds
$c_p$, but suffices for the sharp universal bound when $n\ge3$.

\subsection{The estimate for the multiplier}
The derivative of $(d+\delta)^{-1/p}u$ contains two terms.
The following inequality combines them so that the first term on
the right can be evaluated by the Euler equation. The coefficient
of the remaining term determines the threshold in
Proposition~\ref{removability}.

\begin{lem}\label{alg}
Let $1<p<\infty$ and put $|X|^{p-2}X=0$ for $X=0$. Set $A_p=1$ for $1<p<2$ and $A_p=p((p-1)/p)^{p-1}$ for $p\ge2$.
Then for all $X,Y\in\R^n$,
\begin{equation}\label{both}
 |X-Y/p|^p\le A_p\big(|X|^p-|X|^{p-2}X\cdot Y\big)+k_p|Y|^p .
\end{equation}
\end{lem}

\begin{proof}[Proof of Lemma~\ref{alg}]
For $p\ge2$ and $0\le t\le1$ put
\[
 \Theta(t)=A_p\left(\left|X-\frac{tY}p\right|-(p-1)\frac{t|Y|}p\right)
 \left(\left|X-\frac{tY}p\right|+\frac{t|Y|}p\right)^{p-1}.
\]
This is Burkholder's function evaluated at $tY/p$ and $X-tY/p$. Both
arguments change with $t$ along vectors of equal length. By
\cite[(1.6), (1.10) and Remark~1.2, (1.17)]{Bur}, $\Theta$ is concave and
$\Theta(1)\ge|X-Y/p|^p-c_p|Y|^p$. We have $\Theta(0)=A_p|X|^p$. For $X\ne0$
the terms containing $|Y|$ cancel in the derivative at zero, so that
$\Theta'(0+)=-A_p|X|^{p-2}X\cdot Y$. For $X=0$ this holds since
$\Theta(t)=t^p\Theta(1)$. Therefore
\[
 |X-Y/p|^p-c_p|Y|^p\le \Theta(1)\le \Theta(0)+\Theta'(0+)
 =A_p\bigl(|X|^p-|X|^{p-2}X\cdot Y\bigr).
\]
Equality at $X=Y$ shows that $c_p$ is sharp.

For $1<p<2$ we use the estimate
\[
 \bigl||X|^{p-2}X-|Z|^{p-2}Z\bigr|\le 2^{2-p}|X-Z|^{p-1}
\]
(cf.\ the outer terms of \cite[Section~10, (I)]{Lind} by duality).
Here is a direct verification. The case of a zero vector is immediate.
For fixed positive lengths, the squares of the two sides are respectively
affine and concave in the cosine of the angle between $X$ and $Z$.
It therefore suffices to consider collinear vectors. For the same
direction use subadditivity of $s^{p-1}$ on $[0,\infty)$, and for
opposite directions use its concavity.
Integrating along the segment and using this estimate with $Z=X-tY/p$ gives
\[
 |X-Y/p|^p-|X|^p+|X|^{p-2}X\cdot Y
 =\int_0^1\bigl(|X|^{p-2}X-|Z|^{p-2}Z\bigr)\cdot Y\dd t
 \le \frac{2^{2-p}}{p^p}|Y|^p .
\]
\end{proof}

For $1<p<2$ this argument cannot recover $c_p$. Indeed, putting
$X=0$ and $Y\ne0$ in \eqref{both} forces $k_p\ge p^{-p}>c_p$
regardless of the choice of $A_p$. This explains why we return
to the linear Dirichlet problem in Section~\ref{sec:sub}.

\subsection{Weighted integrability of variational solutions}

Let $V$ be the closure of the zero extensions of $\Ctest(D)$ in
$W^{1,p}(\Rn)$. For each $u\in V$, both $u$ and $\nabla u$ vanish
almost everywhere outside $D$. By approximation and Fatou's lemma,
\eqref{hardy} extends to $V$ with integrals over $D$.

\begin{lem}\label{weighted}
Assume the hypotheses of Proposition~\ref{removability}. For any real
$f\in C_c^\infty(\R^n)$, let $u\in V$ be the unique maximizer of
\[
 \int_{\R^n}fu\dx-\mathcal J(u),\qquad \mathcal J(u)=\frac1p\int_{\Rn} (|\nabla u|^p+|u|^p)\dx .
\]
Then
\begin{equation}\label{extra}
 \int_D\frac{|\nabla u|^p+|u/d|^p}{d}\dx<\infty.
\end{equation}
\end{lem}
\begin{proof}[Proof of Lemma~\ref{weighted}]
On the reflexive space $V$ the functional
$\mathcal J(v)-\int_{\Rn}fv\dx$ is continuous, coercive and strictly convex.
It has a unique minimizer. Its Euler equation is
\begin{equation}\label{euler}
 \int_D (|\nabla u|^{p-2}\nabla u\cdot\nabla\phi
     +|u|^{p-2}u\phi)\dx=\int_D f\phi\dx
 \quad(\phi\in V).
\end{equation}
The multiplier $w=(d+\delta)^{-1/p}$ is bounded and Lipschitz
for each fixed $\delta>0$, as is $w^p$. Multiplication by either
preserves $V$, by approximation and interior mollification.
Use $\phi=w^pu$ in \eqref{euler}. With
$X=\nabla u$, $Y=u\nabla d/(d+\delta)$, we get
\[
 \int_D w^p(|X|^p-|X|^{p-2}X\cdot Y)\dx
 =\int_D w^p(fu-|u|^p)\dx.
\]
Since $\nabla(wu)=w(X-Y/p)$ and $|\nabla d|\le1$ almost everywhere,
\eqref{both} yields
\begin{equation}\label{multgrad}
 \int_D |\nabla(wu)|^p\dx
 \le A_p\int_D w^p(fu-|u|^p)\dx
       +k_p\int_D\frac{|u|^p}{(d+\delta)^{p+1}}\dx .
\end{equation}
Apply \eqref{hardy} to $wu$ and use
$(d+\delta)^{-p}\le d^{-p}$. Dropping the nonpositive term
$-A_p\int w^p|u|^p$, we find
\[
 (\lambda-k_p)\int_D\frac{|u|^p}{d^p(d+\delta)}\dx
 \le (A_p\|f\|_{p'}+\beta\|u\|_p^{p-1})\|u/d\|_{L^p(D)} ,
\]
where the norms are finite by \eqref{hardy}.
Monotone convergence gives $\int_D |u|^p/d^{p+1}<\infty$.
The bound in \eqref{multgrad} is therefore uniform
in $\delta$. The triangle inequality in its $p$th-power form,
applied to $wX=\nabla(wu)+wY/p$, gives a uniform bound on
$\int_D w^p|\nabla u|^p$. Hence the integral
${\int_D |\nabla u|^p/d}$ is finite by monotone convergence.
\end{proof}

\subsection{Cutoffs and local deformations}

\begin{proof}[Proof of Proposition~\ref{removability}]
Let $u$ maximize the functional of Lemma~\ref{weighted} for a fixed
source $f$. Define $u_t=\eta_t u$, using the distance cutoff
in \eqref{stripcut}. We have $u_t\in V$ and $u_t=0$ on $\{d\le t\}$.
Only the strip $D_t=D\cap\{d<2t\}$ contributes to the energy
difference. By \eqref{extra},
\begin{equation}\label{stripcost}
 \int_{D_t} (|\nabla u|^p+|u/d|^p)\dx=o(t)
 \qquad(t\downarrow0),
\end{equation}
since the left side is bounded by $2t$ times the integral in
\eqref{extra} over $D_t$. As $|\nabla u_t|\le|\nabla u|+2|u|/d$
on $D$, we obtain $|\mathcal J(u_t)-\mathcal J(u)|=o(t)$. Also
$\int_{D_t}|u|^p\dx\le(2t)^p\int_{D_t}|u/d|^p\dx=o(t^{p+1})$.
Thus H\"older's inequality gives
\[
 \left|\int_{\Rn} f(u-u_t)\dx\right|
 \le \|f\|_{p'}\left(\int_{D_t}|u|^p\dx\right)^{1/p}
 =o(t^{1+1/p}).
\]

For $\ell\in W^{-1,p'}(\Rn)=(W^{1,p}(\Rn))^*$ let
$\langle\ell,v\rangle$ denote the value of $\ell$ at $v$, where a function
$f$ acts by $\langle f,v\rangle=\int_{\Rn}fv\dx$. Put
\[
 E(\ell)=\sup_{v\in V}\big(\langle\ell,v\rangle-\mathcal J(v)\big)
        =\frac1{p'}\|\ell|_V\|_{V^*}^{p'} .
\]
The last equality follows by optimizing along rays with
$\|v\|_V=(p\mathcal J(v))^{1/p}$, the norm of $W^{1,p}(\Rn)$ used here. Testing \eqref{euler} with $u$ gives
$E(f)=(p-1)\mathcal J(u)$. In particular,
\[
 \int_{\Rn}f u_t\dx-\mathcal J(u_t)=E(f)-o(t).
\]

Let $\Phi_s$, $s\in\R$, be the flow of a smooth vector field $Z$ with compact
support in $B$, extended by zero to $\Rn$. Thus
$\partial_s\Phi_s(x)=Z(\Phi_s(x))$, $\Phi_0(x)=x$ and
$\Phi_s(B)=B$. Write
\[
 T_sv=v\circ\Phi_{-s},\qquad
 \langle S_s\ell,v\rangle=\langle\ell,T_{-s}v\rangle .
\]
Both families are groups of bounded linear operators on their
respective spaces. Indeed, the equation for the derivative of the
flow gives $\|D\Phi_{\pm s}\|_\infty\le e^{|s|\|DZ\|_\infty}$ in operator
norm. In this proof we fix $C=(n+p)\|DZ\|_\infty$. A change of variables gives
\[
 \mathcal J(T_s v)\le e^{C|s|}\mathcal J(v)
 \qquad(v\in W^{1,p}(\Rn)).
\]
Here we used $|\det D\Phi_s|\le\|D\Phi_s\|_\infty^n$.

Take $s\ne0$ and $t=(1+\|Z\|_\infty)|s|$. We claim that $T_su_t\in V$.
Indeed, approximate $u$ by $u_j\in\Ctest(D)$ in $W^{1,p}(\Rn)$.
The functions $T_s(\eta_t u_j)$ have compact support in $B$.
Their supports have distance at least $t-|s|\|Z\|_\infty>0$ from
$F$, since $|\Phi_s(x)-x|\le |s|\|Z\|_\infty$. Hence these functions
belong to $V$ by interior mollification, and they converge to
$T_su_t$ for fixed $s$. This proves the claim. Using $T_su_t$
in the definition of $E(S_sf)$ gives
\begin{align}
 E(S_sf)&\ge\int_{\Rn}f u_t\dx-e^{C|s|}\mathcal J(u_t)\notag\\
 &\ge E(f)-\frac{e^{C|s|}-1}{p-1}E(f)-o(|s|)
 \qquad(s\to0).\label{transbound}
\end{align}

For smooth compactly supported $f$ the function
$S_sf=(f\circ\Phi_{-s})|\det D\Phi_{-s}|$ is locally
Lipschitz as a function of $s$ in $L^{p'}(\Rn)$ and therefore also
in the dual norm. Consequently $g(s)=E(S_sf)$ is locally Lipschitz.
At every differentiability point $s$, apply \eqref{transbound}
to the smooth source $S_sf$ with increments of either sign. Since
$S_rS_s=S_{s+r}$, we obtain $|g'(s)|\le Cg(s)/(p-1)$.
Integration in both directions gives
\[
 E(S_sf)\le e^{C|s|/(p-1)}E(f)\qquad(s\in\R).
\]
The constant is independent of $f$.

This estimate extends by continuity to every $\ell\in W^{-1,p'}(\Rn)$.
Indeed, by Hahn--Banach applied to the embedding
$v\mapsto(v,\nabla v)$ and by $L^p$ duality,
\[
 \langle\ell,v\rangle=\int_{\Rn}(av+b\cdot\nabla v)\dx,
 \qquad a\in L^{p'}(\Rn),\quad b\in L^{p'}(\Rn,\Rn).
\]
Approximate $a,b$ in $L^{p'}$ by smooth compactly supported
$a_j,b_j$. Integration by parts and H\"older's inequality give
$a_j-\operatorname{div}b_j\to\ell$ in $W^{-1,p'}(\Rn)$.

If $\ell$ vanishes on $V$, then $E(S_{-s}\ell)=0$, so
$\langle\ell,T_sv\rangle=\langle S_{-s}\ell,v\rangle=0$ for
every $v\in V$. Since $V$ is closed, Hahn--Banach gives
$T_sV\subset V$.

Finally, fix $x\in D$ and $y\in B$. Choose $r>0$ so small that
$B_r(x)\subset D$ and the closed $r$-neighborhood of the segment
$[x,y]$ lies in $B$. Choose $Z$ equal to $y-x$ on that neighborhood
and supported compactly in $B$. Then $\Phi_1$ translates $B_r(x)$
onto $B_r(y)$. Since $\Ctest(B_r(x))\subset V$, invariance gives
$\Ctest(B_r(y))\subset V$. A partition of unity yields
$\Ctest(B)\subset V$. Thus the zero extensions of $\Ctest(D)$ are
dense in $W^{1,p}_0(B)$, and Lemma~\ref{capcriterion} proves the claim.
\end{proof}

\section{The half-space bound below two}\label{sec:sub}

To recover $c_p$ below two we use the linear Dirichlet problem.
The half-space model $G=d$ explains the choice of test function.
In this model $G^q/d^{q+1}=1/d$ has a logarithmically divergent
integral near the boundary, while $G^{q/p}d^{-(q-p+1)/p}$
is the critical power $d^{(p-1)/p}$. We regularize the distance
in the denominator and use the strict inequality $\lambda>c_p$
to bound the integral uniformly. A differential inequality for
$|\nabla G|^q$ then allows us to improve its weight in finitely
many steps until we can apply Lemma~\ref{extend}.

Let $p_n\le p<2$ and let $B$ be an open ball meeting $\Om$.
We assume that \eqref{hardy} holds with some $\lambda>c_p$ and
$\beta\ge0$ for all $u\in\Ctest(B\cap\Om)$, with the original distance $d$
to $F$.
Fix a connected component $D$ of $B\cap\Om$ and a nonzero $f\in\Ctest(D)$
with $f\ge0$. Let $G\in H^1_0(D)$ solve $-\Delta G=f$ in $D$.
Existence follows from the Poincar\'e inequality and Lax--Milgram.
The negative part test, interior regularity and the strong minimum
principle give $G>0$ in $D$. Since $D$ is bounded, $G\in W^{1,p}_0(D)$.
By approximation, \eqref{hardy} holds on this space, so $G/d\in L^p(D)$.

We take $q=2(p-1)$, except when $n=2$ and $p=3/2$.
At that endpoint choose $q>1$ so close to one that $q<p$
and $q-p+1<p\lambda^{1/p}$. Set $\theta =1-(n-2)/(q(n-1))$. Then
\begin{equation}\label{parameters}
 1<q<p,\quad q\ge2(p-1),\quad q-p+1<p\lambda^{1/p},
 \quad 0<\theta \le1,\quad \frac1\theta \le 2(p-1).
\end{equation}
For $q=2(p-1)$ the last inequality is equivalent to
$2(p-1)-(n-2)/(n-1)\ge1$, exactly the condition $p\ge p_n$.
At the exceptional endpoint $\theta =1=2(p-1)$.
Below $Y=\nabla d$, and $\delta,\rho>0$ are regularization parameters.
The constants $C$ and those implied in $O(\cdot)$ are independent of them. We specify separately
which integrals are finite only for fixed $\delta$.

\begin{lem}[Initial weighted estimate]\label{initialweight}
For every $B'\Subset B$, the functions $G^q/d^{q+1}$ and
$|\nabla G|^q/d$ are integrable on $D\cap B'$.
\end{lem}
\begin{proof}[Proof of Lemma~\ref{initialweight}]
Let $r=d+\delta$, $0<\delta<1$, $X=r\nabla G/G$ and
$\dd\nu=G^q r^{-q-1}\dx$. Choose $0\le\chi\le1$ in $\Ctest(B)$.
Since $1<q<2$, we first test the equation for $G$ with
$(G+\eps)^{q-1}-\eps^{q-1}$, $\eps>0$. This is a Lipschitz function of $G$
vanishing at zero. The right side is bounded by $\int_D fG^{q-1}\dx$.
Monotone convergence on the left gives
$\int_D G^{q-2}|\nabla G|^2\dx<\infty$.
Now test with
\[
 \chi^2\big((G+\eps)^{q-1}-\eps^{q-1}\big)r^{1-q}.
\]
At fixed $\delta>0$, the factor $\chi^2r^{1-q}$ and its gradient
are bounded. Monotone convergence for the term with
$(G+\eps)^{q-2}|\nabla G|^2$ and dominated convergence for the other
terms give, as $\eps\downarrow0$,
\begin{equation}\label{first}
 (q-1)\int_D\chi^2(|X|^2-X\cdot Y)\dd\nu
 =\int_D f\chi^2 G^{q-1}r^{1-q}\dx
 -2\int_D \chi r X\cdot\nabla\chi\dd\nu .
\end{equation}
Similarly, approximating $G^{q/p}$ by $(G+\eps)^{q/p}-\eps^{q/p}$
gives $G^{q/p}\in W^{1,p}_0(D)$, since
\[
 G^{q-p}|\nabla G|^p
 =\big(G^{q-2}|\nabla G|^2\big)^{p/2}G^{q(1-p/2)}
\]
is integrable by H\"older's inequality. The regularized powers
converge in the Sobolev norm by domination.

Write $M=\int_D\chi^2\dd\nu$ and $J=\int_D\chi^2|X|^2\dd\nu$.
The source term in \eqref{first} is bounded uniformly in $\delta$
since $d$ is bounded below on $\supp f$. To control the cutoff terms,
observe that for $0\le s\le q$,
\[
 \int_D G^q r^{-s}\dx\le \int_D G^{q-s}(G/d)^s\dx
 \le |D|^{1-q/p}\|G\|_p^{q-s}\|G/d\|_p^s .
\]
In particular $\int_D r^2|\nabla\chi|^2\dd\nu\le C$ by taking
$s=q-1$. Thus \eqref{first} and Cauchy--Schwarz give
\begin{equation}\label{moment}
 J-\int_D\chi^2 X\cdot Y\dd\nu=O(1+\sqrt J),\qquad
 J\le C(1+M).
\end{equation}
Put $a=q-p+1$, so $a=p-1$ when $q=2(p-1)$. Since $|Y|=1$ a.e.,
expansion and \eqref{moment} yield
\begin{align}
 \int_D\chi^2 |qX-aY|^2\dd\nu
 &=a^2M+q\bigl(2(p-1)-q\bigr)J+O(1+\sqrt M)\notag\\
 &\le a^2M+O(1+\sqrt M).\label{squaretest}
\end{align}
The coefficient of $J$ vanishes for $q=2(p-1)$ and is negative at the
exceptional planar endpoint.

Now take $v=\chi^{2/p}G^{q/p}r^{-a/p}\in W^{1,p}_0(D)$.
Since $a+p=q+1$ and $r\ge d$, we have $\int_D|v/d|^p\dx\ge M$.
Moreover
\[
 p\nabla v=\frac{v}{r}(qX-aY)
       +2\chi^{2/p-1}G^{q/p}r^{-a/p}\nabla\chi .
\]
The $L^p$ norms of $v$ and the last term are bounded uniformly
by the preceding estimate with $s=a$. Since
$|v/r|^p\dx=\chi^2\dd\nu$, \eqref{hardy} and H\"older's inequality give
\[
 p\lambda^{1/p}M^{1/p}
 \le M^{1/p-1/2}
      \left(\int_D\chi^2 |qX-aY|^2\dd\nu\right)^{1/2}+C .
\]
If $M\to\infty$ along a sequence of values of $\delta$, dividing by $M^{1/p}$ and using
\eqref{squaretest} gives $p\lambda^{1/p}\le a$, contrary to
\eqref{parameters}. Thus $M$ and $J$ are bounded. Now
$\int_D\chi^2|X|^q\dd\nu\le J^{q/2}M^{1-q/2}$ and
$|X|^q\dd\nu=|\nabla G|^q r^{-1}\dx$. Taking $\chi=1$ on $B'$
and using monotone convergence as $\delta\downarrow0$, we obtain
\begin{equation}\label{start}
 \int_{D\cap B'}\left(\frac{G^q}{d^{q+1}}
            +\frac{|\nabla G|^q}{d}\right)\dx<\infty .
\end{equation}
\end{proof}

\begin{lem}[Differential inequality for the gradient]\label{gradientbochner}
Put $W=|\nabla G|^q$. Wherever $G$ is harmonic, we have
\begin{equation}\label{boch}
 \Delta W\ge \theta \frac{|\nabla W|^2}{W}
\end{equation}
in distributions, with the right side defined to be zero at zeros of $W$.
\end{lem}
\begin{proof}[Proof of Lemma~\ref{gradientbochner}]
The Hessian $\nabla^2G$ is symmetric and trace-free. It satisfies
$|\nabla^2G|^2\ge n|\nabla^2G\,e|^2/(n-1)$ for every unit vector $e$.
Indeed, take $e$ as the first coordinate vector and apply
Cauchy--Schwarz to the remaining diagonal entries, counting
the off-diagonal entries twice. For $S=|\nabla G|^2+\tau$,
$\tau>0$, this gives $S|\nabla^2G|^2\ge n|\nabla^2G\,\nabla G|^2/(n-1)$. Hence
\[
 \Delta S^{q/2}
 =qS^{q/2-1}|\nabla^2G|^2+q(q-2)S^{q/2-2}|\nabla^2G\,\nabla G|^2
 \ge \theta \frac{|\nabla S^{q/2}|^2}{S^{q/2}} .
\]
Test against a nonnegative smooth function of compact support
and let $\tau\downarrow0$. Local uniform convergence of $S^{q/2}$
and Fatou's lemma prove \eqref{boch} and the local integrability
of the density on the right.
\end{proof}

\begin{lem}[Improvement of the weight]\label{weightgain}
Suppose that for some $b$ with $p-q<b\le p-1$,
\[
 \int_{D\cap B'} W d^{b-p}\dx<\infty\qquad(B'\Subset B).
\]
Then the same estimate holds with $b$ replaced by $b-\kappa$, where
\[
 \kappa=\min\left\{b-(p-q),\
                   \frac{p^2\lambda^{2/p}-(p-1)^2}{16}\right\}.
\]
\end{lem}
\begin{proof}[Proof of Lemma~\ref{weightgain}]
For $0<\delta<1$ put
\[
 P=d^b(d+\delta)^{-\kappa},\quad b_{\delta}=b-\kappa\frac{d}{d+\delta},\quad
 X=d\nabla W/W,\quad \dd\mu=WP d^{-p}\dx ,
\]
taking $X=0$ at zeros of $W$. Thus $d\nabla P=P b_{\delta}Y$ and
$0<p-q\le b-\kappa\le b_{\delta}\le b$. Choose $0\le\chi\le1$ in
$\Ctest(B\setminus\supp f)$ and set
\[
 M=\int_D\chi^2\dd\mu,\qquad J=\int_D\chi^2|X|^2\dd\mu .
\]
For fixed $\delta$, $M$ is finite by the hypothesis since
$P\le\delta^{-\kappa}d^b$. We first prove
\begin{equation}\label{second}
 \theta J+\int_D\chi^2(b_{\delta}+2-p) X\cdot Y\dd\mu
 \le -2\int_D\chi\,d\, X\cdot\nabla\chi\dd\mu\le C\sqrt J .
\end{equation}

Test \eqref{boch} with $\chi^2\eta_\rho^2 P d^{2-p}$, where $\eta_\rho$ is
the cutoff \eqref{stripcut} with $t=\rho$.
Since $\partial D\cap B\subset F$, the test has compact support
in $D\setminus\supp f$. Its Lipschitz regularity suffices by
interior mollification. On expanding the gradient we obtain
the first inequality in \eqref{second} with $\eta_\rho^2$ in
each integral and an extra term on the right,
\[
 -2\int_D\chi^2\eta_\rho\, d\, X\cdot\nabla\eta_\rho\dd\mu .
\]
Put $J_\rho=\int_D\chi^2\eta_\rho^2|X|^2\dd\mu$. As
$d|\nabla\eta_\rho|\le2$, the extra term has absolute value at most
$4\sqrt{J_\rho}(\int_{D\cap\{d<2\rho\}}\chi^2\dd\mu)^{1/2}$.
Also $\int_D d^2|\nabla\chi|^2\dd\mu\le C$, since
$P\le d^{b-\kappa}$, $2-p>0$ and $W\in L^1(D)$.
Cauchy--Schwarz now gives
\[
 \theta \sqrt{J_\rho}\le (b+2-p)\sqrt M+C+
 4\left(\int_{D\cap\{d<2\rho\}}\chi^2\dd\mu\right)^{1/2}.
\]
Thus $J_\rho$ is bounded in $\rho$ for fixed $\delta$.
Monotone convergence gives $J<\infty$ and the extra term tends
to zero. The other mixed terms pass to the limit by dominated
convergence using Cauchy--Schwarz. This proves \eqref{second}.

Next take $v=(\chi^2 WP)^{1/p}$. Where $\chi W>0$ we have
\[
 p\nabla v=\frac{v}{d}(X+b_{\delta}Y)+2\chi^{2/p-1}(WP)^{1/p}\nabla\chi .
\]
This formula holds weakly with both terms set to zero where $v=0$.
Indeed, on compact subsets of the harmonic region approximate
$W^{1/p}$ by $(W+\eps)^{1/p}-\eps^{1/p}$. The $p$th power of
the gradient is bounded by
$p^{-p}(|\nabla W|^2/W)^{p/2}W^{1-p/2}$, locally integrable
by Lemma~\ref{gradientbochner} and H\"older's inequality.
The $L^p$ norms of $v$ and the term involving $\nabla\chi$ are
uniformly bounded since $P\le d^{b-\kappa}$. For the first term use
$|v/d|^p\dx=\chi^2\dd\mu$ and
$\int_D\chi^2|X|^p\dd\mu\le J^{p/2}M^{1-p/2}<\infty$ at fixed $\delta$.
Finally,
\[
 \int_D |v|^p|\nabla\eta_\rho|^p\dx
 \le 2^p\int_{D\cap\{d<2\rho\}}\chi^2\dd\mu\longrightarrow0
 \qquad(\rho\downarrow0,\ \delta\text{ fixed}).
\]
Thus $\eta_\rho v\to v$ in $W^{1,p}(D)$ by dominated convergence
for the remaining terms, and $v\in W^{1,p}_0(D)$.
Applying \eqref{hardy} and the triangle inequality yields
\begin{equation}\label{limiting}
 p\lambda^{1/p} M^{1/p}
 \le \left(\int_D\chi^2|X+b_{\delta}Y|^p\dd\mu\right)^{1/p}+C .
\end{equation}

Suppose $M\to\infty$ along a sequence of values of $\delta$. Equation \eqref{second}
gives $\limsup\sqrt{J/M}\le (b+2-p)/\theta $ and, since $|b_{\delta}-b|\le\kappa$,
\[
 (b+2-p)\int_D\chi^2 X\cdot Y\dd\mu
 \le-\theta J+\kappa\sqrt{JM}+C\sqrt J .
\]
Expanding the square and using
\[
 \int_D\chi^2 b_{\delta} X\cdot Y\dd\mu
 \le b\int_D\chi^2 X\cdot Y\dd\mu+\kappa\sqrt{JM},
\]
together with $0\le b_{\delta}\le b$ and $b/(b+2-p)\le1$, gives
\begin{equation}\label{squaregrad}
 \int_D\chi^2|X+b_{\delta}Y|^2\dd\mu
 \le b^2M+\left(1-\frac{2b\theta }{b+2-p}\right)J
      +4\kappa\sqrt{JM}+2C\sqrt J .
\end{equation}
By \eqref{parameters}, $(b+2-p)/\theta \le1/\theta \le2(p-1)<2$. After division
by $M$, the contribution of the first two terms is affine in $J/M$.
Its maximum over $[0,((b+2-p)/\theta )^2]$ is attained at an endpoint.
The limit superior of the left side divided by $M$ is therefore at most
\[
 \max\left\{b^2,\left(\frac{b+2-p}{\theta}-b\right)^2\right\}
 +8\kappa\le (p-1)^2+8\kappa .
\]
Indeed, both expressions before squaring are nonnegative and
nondecreasing in $b$, and at $b=p-1$ the second is $1/\theta -(p-1)\le p-1$.
H\"older's inequality in \eqref{limiting} would now imply
$p^2\lambda^{2/p}\le(p-1)^2+8\kappa$, contradicting the choice of
$\kappa$ since $p^2\lambda^{2/p}>(p-1)^2$.
Thus $M$ is bounded independently of $\delta$. For each
$B'\Subset B$ choose $\chi=1$ near $F\cap\overline{B'}$, which
is disjoint from $\supp f$. Monotone convergence as $\delta\downarrow0$
gives the claim there. On the rest of $D\cap B'$ the distance is
bounded below and $W\in L^1(D)$.
\end{proof}

\begin{proof}[Proof of Theorem~\ref{positive}]
For $p\ge2$ the assertion follows from Proposition~\ref{removability}.
For $p_n\le p<2$ assume \eqref{hardy} on $\Ctest(B\cap\Om)$ with
$\lambda>c_p$ as above. Lemma~\ref{initialweight} gives the hypothesis of
Lemma~\ref{weightgain} at $b=p-1$.
At every step except possibly the last, $b$ decreases by the fixed
positive amount $(p^2\lambda^{2/p}-(p-1)^2)/16$. We therefore reach
$b=p-q$ in finitely many steps and obtain
\begin{equation}\label{flux}
 \int_{D\cap B'} \left(\frac{|\nabla G|}{d}\right)^q\dx<\infty
 \qquad(B'\Subset B).
\end{equation}
By H\"older's inequality, Lemma~\ref{extend} applies. Hence every
compact $A\subset F\cap B$ has zero $2$-capacity and, by
Lemma~\ref{capcriterion}, zero $p$-capacity. Taking arbitrarily large balls
meeting $\Om$ proves the global assertion. A complement with nonempty
interior has positive $p$-capacity, which proves the remaining bound.
\end{proof}

\section{The sharp bound and equality cases for general exponents}\label{sec:extrema}

We prove Theorem~\ref{univ} first for the strong constant. The
removability argument gives the required estimate for $p\ge2$ or
$n\ge3$. In the remaining planar case we compare different exponents.
Finally, rescaling reduces both the weak and local bounds to
the strong inequality on a limiting domain.

\subsection{The sharp point constant and a second pole}\label{poles}

When $1<p<n$ and the complement has zero $p$-capacity,
criticality of the point Hardy weight excludes a second point
in the equality case.

\begin{lem}\label{pointlemma}
Suppose $\capo(F)=0$. Then $H_p(\Om)\le\npt$. If $p<n$,
equality holds if and only if $F$ is a singleton.
\end{lem}

\begin{proof}[Proof of Lemma~\ref{pointlemma}]
Since $F$ has zero capacity, it is null. If $H_p(\Om)=0$, the bound
is immediate. For $p<n$ equality is then impossible, and $F$ cannot
be a singleton by the point inequality \cite[Theorem~1.5]{DP}.
Otherwise Lemma~\ref{capcriterion} and Fatou's lemma give, for every
$\phi\in\Ctest(\Rn)$,
\[
 \int_\Om\frac{|\phi|^p}{d^p}\dx
 \le \frac{1}{H_p(\Om)}\int_{\Rn}|\nabla\phi|^p\dx<\infty.
\]
Fix $y\in F$. Since $d\le|x-y|$, a test equal to one near $y$
contradicts this estimate if $p\ge n$.

For $1<p<n$ the positive $p$-harmonic function
$G(x)=|x-y|^{(p-n)/(p-1)}$ on punctured space tends to infinity at
$y$ and to zero at infinity. By \cite[Theorem~1.5]{DP} the weight
$((p-1)/p)^p|\nabla G/G|^p=\npt|x-y|^{-p}$ is critical. This means that the
Hardy inequality holds with this weight, but fails if any nonzero
nonnegative function is added to the weight. Thus $H_p(\Om)\le\npt$,
with equality on punctured space. A second point $z\in F$ excludes
equality. In fact, equality would imply
\begin{equation}\label{two}
 \int_{\Rn}|\nabla\phi|^p\dx\ge
 \npt\int_{\Rn}
 \max\{|x-y|^{-p},|x-z|^{-p}\}|\phi|^p\dx .
\end{equation}
On a closed ball contained in $\{x:0<|x-z|<|x-y|\}$ the second
weight exceeds the first by a positive minimum. Thus one could add
a nonzero nonnegative smooth potential supported in this ball to the
point weight, contradicting criticality.
\end{proof}

\begin{proof}[Proof of Theorem~\ref{univ}, strong bound and \eqref{rigid} for
$p\ge2$ or $n\ge3$]
For $p\ge2$, Proposition~\ref{removability} and
Lemma~\ref{pointlemma} already give the strong assertion in
Theorem~\ref{univ}. Indeed, if $H_p>c_p$, then $F$ has
zero $p$-capacity and the lemma applies. If $H_p\le c_p$, the
bound is immediate and equality at a larger point constant is
impossible. If $n\ge3$ and $1<p<2$, observe that
\[
 2^{2-p}\le 3-p < (3-p)^p\le(n-p)^p .
\]
The first inequality is the chord bound for $2^s$, $0\le s\le1$.
Thus $k_p<\npt$. If $H_p(\Om)\ge\npt$, Proposition~\ref{removability}
forces $\capo(F)=0$, and Lemma~\ref{pointlemma} gives equality
and shows that $F$ is a singleton. Conversely, the point inequality
is sharp on punctured space.
\end{proof}

\subsection{The planar case and equality below \texorpdfstring{$3/2$}{3/2}}\label{plane}

Let $n=2$. We write $H_p$ for $H_p(\Om)$. For $3/2\le p<2$, Theorem~\ref{positive} and
Lemma~\ref{pointlemma} give $H_p\le c_p$, since otherwise the
complement would be removable and $H_p\le P_{2,p}\le c_p$.
For smaller exponents we use Barbatis and Lamberti
\cite[Theorem~2]{BL}, who proved on any domain that
\begin{equation}\label{BLmono}
 p\big(1+H_p^{1/p}\big)\le q\big(1+H_q^{1/q}\big)
 \qquad(1<p<q).
\end{equation}
Taking $q=3/2$ gives $pH_p^{1/p}\le2-p$.
This proves the planar strong bound. At $q=3/2$ the half-space
and point constants coincide, so this comparison alone does not
identify the equality cases for $p<3/2$.

For equality we retain the mixed term in the power substitution
behind \eqref{BLmono}. The resulting quadratic inequality is treated in
Lemma~\ref{cast} of Appendix~\ref{app:plane} using Castillon's
Theorem~A \cite{C}.

\begin{proof}[Proof of Theorem~\ref{univ}, planar equality in \eqref{rigid}]
Suppose $1<p<3/2$ and $H_p=P_{2,p}$. For a nonzero real $\phi\in\Ctest(\Om)$
take $v=|\phi|^{2/p}d^{-(2-p)/p}$, as in \cite[Theorem~2]{BL}.
This test is admissible by interior mollification. We have
\[
 \nabla v=\frac{\operatorname{sgn}\phi}{p}
       \left|\frac{\phi}{d}\right|^{(2-p)/p}
       \left(2\nabla\phi-(2-p)\frac{\phi}{d}\nabla d\right).
\]
The hypothesis $H_p=P_{2,p}$, the definition \eqref{strongp} and H\"older's inequality yield
\[
 (2-p)^p\|\phi/d\|_2^2\le p^p\int_\Om|\nabla v|^p\dx
 \le \|\phi/d\|_2^{2-p}
 \left(\int_\Om |2\nabla\phi-(2-p)\phi\nabla d/d|^2\dx\right)^{p/2}.
\]
Divide by $\|\phi/d\|_2^{2-p}$ and raise to the power $2/p$. Since
$|\nabla d|=1$ almost everywhere, the terms $(2-p)^2\|\phi/d\|_2^2$ cancel, leaving
\[
 \int_\Om|\nabla\phi|^2\dx
 \ge (2-p)\int_\Om\phi\nabla\phi\cdot\nabla d/d\dx
 =\frac{2-p}{2}\langle\Delta(-\log d),\phi^2\rangle .
\]
Now $(2-p)/2>1/4$, so Lemma~\ref{cast} gives zero $2$-capacity.
By Lemma~\ref{capcriterion} the $p$-capacity also vanishes.
Lemma~\ref{pointlemma} proves both directions.
\end{proof}

\subsection{Rescaling and the gap below the sharp constant}\label{seclimit}

For the upper semicontinuity of the strong constant we follow
Marcus, Mizel and Pinchover \cite[Appendix~A, Lemma~12, (A.3)]{MMP}.
We give the details for each component of the limiting open set
and include the weak and local constants.

\begin{lem}[Limits of rescaled domains]\label{geom}
For $j\ge1$ let $\Om_j\subsetneq\Rn$ be domains, $x_j\in\Om_j$ and
$r_j=\dist(x_j,\Rn\setminus\Om_j)$. After passage to a subsequence,
the distances to the complements of $(\Om_j-x_j)/r_j$ converge locally
uniformly in $\Rn$ to the distance to a closed set $E$ with
$\dist(0,E)=1$. For every component $U$ of $\Rn\setminus E$ we have
\begin{equation}\label{limstrong}
 \limsup_j H_p(\Om_j)\le H_p(U)
\end{equation}
along this subsequence. If $\Om_j=\Om$ and $r_j\to0$, then
$\Hwp(\Om)\le H_p(U)$. If also $x_j\to y\in\partial\Om$, then
$h_p(y)\le H_p(U)$.
\end{lem}

\begin{proof}[Proof of Lemma~\ref{geom}]
Write $F_j=((\Rn\setminus\Om_j)-x_j)/r_j$. The distances $d_j=\dist(\cdot,F_j)$
are $1$-Lipschitz and $d_j(0)=1$. By Arzel\`a--Ascoli and a diagonal
argument they converge locally uniformly along a subsequence to a
$1$-Lipschitz function $d_\infty$. Put $E=\{d_\infty=0\}$. For each
$x$, nearest points to $x$ in $F_j$ stay bounded. Every cluster point
$z$ belongs to $E$ and satisfies $|x-z|=d_\infty(x)$. The Lipschitz
property gives the reverse comparison, so $d_\infty=\dist(\cdot,E)$.
Every point of $E$ is a limit of points in $F_j$, since $d_j$ tends
to zero there. On any component $U$ of $\Rn\setminus E$, the limit
equals the distance to $\partial U$, as the open segment
to a nearest point lies in $U$.

For $0\ne v\in\Ctest(U)$ the distances $d_j$ are bounded away from zero on
$\supp v$ for large $j$. Thus $v((\,\cdot-x_j)/r_j)$ is a test
function on $\Om_j$. Its quotient converges to the quotient of $v$ in $U$,
giving \eqref{limstrong}. For a fixed domain and $r_j\to0$, any
pair $(\lambda,\beta)$ for which \eqref{hardy} holds gives
\[
 \lambda\int_{\supp v}\frac{|v|^p}{d_j^p}\dx
 \le \int_{\Rn}|\nabla v|^p\dx+
       \beta r_j^p\int_{\Rn}|v|^p\dx .
\]
Pass to the limit before taking the supremum in $\lambda$.
If $x_j\to y$, the original test supports eventually lie in every
prescribed neighborhood of $y$, so the same proof applies when
\eqref{hardy} is assumed only for tests supported near $y$.
\end{proof}

\begin{lem}[Two points at a comparable scale]\label{pairs}
If $F$ contains at least two points, there is an $x\in\Om$ such
that $(F-x)/d(x)$ contains two points in $\overline{B_2(0)}$ at
distance at least one from each other. We call such an $x$ a center.
If $y\in\partial\Om$ is nonisolated in $F$, there are centers tending to
$y$. If $F$ is not uniformly separated, there are centers $x$ with
$d(x)$ arbitrarily small.
\end{lem}
\begin{proof}[Proof of Lemma~\ref{pairs}]
Choose $a\in\Om$ and a nearest point $b\in F$.
If $b$ is nonisolated, take $z\in F$ with $0<s=|z-b|<d(a)$
and let $x\in[b,a]$ satisfy $|x-b|=s$. Then $d(x)=s$ by the
Lipschitz property of $d$, and $|x-z|\le2s$.
If $b$ is isolated, let $z$ be a nearest point in $F\setminus\{b\}$
and take $x=(b+z)/2$. Then $d(x)=|b-z|/2$, by the triangle inequality.
Both constructions give the stated pair.

For nonisolated $y$ first choose $a\to y$, so $b\to y$.
In the isolated case $b\ne y$ and $|b-z|\le|b-y|$, hence
$x\to y$ in either case. Finally, if there is no nonisolated
boundary point then $F=\partial\Om$. Indeed, a nonempty interior of
$F$ would have a boundary point approached by its interior and lying
in $\partial\Om$. Thus, if separation fails in this last case, take
isolated points $b$ with nearest-neighbor distances tending to zero
and use the midpoint construction.
\end{proof}

\begin{proof}[Proof of Theorem~\ref{univ}, local and weak bounds and the uniform gap]
The first two inequalities of \eqref{pbound} follow from the definitions.
Choosing any $x_j\in\Om$ tending to $y$ and using Lemma~\ref{geom}
gives $h_p(y)\le H_p(U)\le\max\{c_p,\npt\}$ by the strong bound
already proved. For $n\le2p-1$ a ball has $H_p=c_p$ and for
$n>2p-1$ punctured space has $H_p=\npt$. Thus equality holds
throughout \eqref{pbound} in the respective examples.

Suppose $n>2p-1$. We first show that for some $\sigma_{n,p}>0$
\begin{equation}\label{gap}
 H_p(\Om)\le\npt-\sigma_{n,p}
 \qquad\text{whenever $F$ contains at least two points}.
\end{equation}
Otherwise take domains $\Om_j$ with at least two points in their
complements and $H_p(\Om_j)\to\npt$. Choose the centers of
Lemma~\ref{pairs} and apply Lemma~\ref{geom}. On a further subsequence
the two marked points converge to distinct points of $E$ by local
uniform convergence of distances. But \eqref{limstrong} forces
$H_p(U)=\npt$, so \eqref{rigid} says that $\Rn\setminus U$ is a
singleton. This contradicts $E\subset\Rn\setminus U$.

If $y$ is nonisolated, use the centers tending to $y$ from
Lemma~\ref{pairs}. Again $E$ contains two points, hence
$h_p(y)\le H_p(U)\le\npt-\sigma_{n,p}$ by \eqref{gap}.
At an isolated point $y$, $d(x)=|x-y|$ in a small punctured
ball, so the point inequality gives $h_p(y)\ge\npt$.
This proves \eqref{localrigid}. If $F$ is not uniformly separated,
choose the centers with $d(x_j)\to0$ instead. The same two-point
argument gives $\Hwp(\Om)\le\npt-\sigma_{n,p}$.

Conversely, suppose that distinct points of $F$ have distance at least
$4r$ for some $r>0$. Then the balls $B_{2r}(y)$, $y\in F$, are disjoint and
$d(x)=|x-y|$ in $B_{2r}(y)$. Take $0\le\chi_y\le1$ smooth, supported in
$B_{2r}(y)$ and equal to one on $B_r(y)$ with $|\nabla\chi_y|\le C/r$, and
define the locally finite field
\[
 Z(x)=\left(\frac{n-p}{p}\right)^{p-1}\sum_{y\in F}
 \chi_y(x)\frac{x-y}{|x-y|^p}\qquad (x\in\Om).
\]
Integration by parts and Young's inequality give, for $u\in\Ctest(\Om)$,
\[
 \int_\Om |\nabla u|^p\dx\ge
 \int_\Om\big(\operatorname{div}Z-(p-1)|Z|^{p/(p-1)}\big)|u|^p\dx .
\]
In $B_r(y)\setminus\{y\}$, $y\in F$, we have $\operatorname{div}Z=p\npt d^{-p}$
and $|Z|^{p/(p-1)}=\npt d^{-p}$, so the potential on the right equals
$\npt d^{-p}$. Outside these balls it is bounded below by $-Cr^{-p}$, where
$C$ depends only on $n$ and $p$, and there $d\ge r$.
Thus \eqref{hardy} holds with $\lambda=\npt$ and
$\beta=(C+\npt)r^{-p}$, proving \eqref{weakrigid}.
\end{proof}

\begin{proof}[Proof of Theorem~\ref{arbitrary}, equality cases]
At $p=2$ the condition $n>2p-1$ reads $n\ge4$, and
$P_{n,2}=(n-2)^2/4$. The conclusions follow from
\eqref{rigid}--\eqref{localrigid} and the statement on $\lambda=\npt$ in
Theorem~\ref{univ}.
\end{proof}

\begin{rem}
In $\R^4$ the domains $\R^4\setminus\{0\}$ and
$\R^4\setminus\mathbb Z^4$ both have weak constant $1$.
Their strong constants are different. The former has constant $1$,
while the latter, denoted by $\Om$, has constant zero. Indeed $d\le1$ on each unit
cube centered at a lattice point. Since the weak constant is $1$,
Theorem~\ref{removal} gives density in $H^1(\R^4)$. A positive
strong constant would therefore imply
$\int_{\R^4}|\nabla v|^2\dx\ge H(\Om)\int_{\R^4}|v|^2\dx$
for all $v\in C_c^\infty(\R^4)$, which is impossible by dilation.
\end{rem}

\begin{rem}[The quadratic gap and two punctures]\label{twogap}
Let $n\ge4$ and let $e_1$ be the first unit coordinate vector. The best
upper bound for $H(\Om)$ among domains whose complements contain at least
two points is $H(\Rn\setminus\{0,e_1\})$, and
\[
 \frac{(n-2)^2}{8}\le H(\Rn\setminus\{0,e_1\})<\frac{(n-2)^2}{4}.
\]
Indeed, averaging the point inequalities at $0$ and $e_1$ gives the
lower estimate, and \eqref{qstrong} gives the strict upper estimate.
If $H(\Om)\le1/4$, the lower estimate gives the claim. Otherwise
Theorem~\ref{removal} gives density in $H^1(\Rn)$. For any two
distinct $y,z\in F$, approximation and Fatou's lemma give
\[
 H(\Om)\int_{\Rn}\frac{|\phi|^2}{\min\{|x-y|,|x-z|\}^2}\dx
 \le\int_{\Rn}|\nabla\phi|^2\dx
 \qquad(\phi\in\Ctest(\Rn\setminus\{y,z\})).
\]
Thus $H(\Om)\le H(\Rn\setminus\{y,z\})$, which equals
$H(\Rn\setminus\{0,e_1\})$ by a similarity.
By Lemmas~\ref{geom} and~\ref{pairs}, the same number bounds $h(y)$
at nonisolated points and $\Hw(\Om)$ when uniform separation fails.
\end{rem}

We turn to the weighted inequality in Problem~8 of Avkhadiev. For $p\ge1$,
$s\in\R$ and $\lambda\ge0$ consider
\begin{equation}\label{weightdef}
 \int_\Om d^{p-s}|\nabla u|^p\dx\ge
 \lambda\int_\Om d^{-s}|u|^p\dx
 \qquad\text{for all }u\in\Ctest(\Om).
\end{equation}
Avkhadiev \cite[(7.13)]{A26} uses $C^1$ functions with compact support,
which is equivalent by interior mollification. For $s=p$ the largest
possible $\lambda$ is $H_p(\Om)$, while Problem~8 concerns $s=2$.

\begin{cor}[Avkhadiev's weighted bound]\label{avcor}
Suppose that \eqref{weightdef} holds with $s=2$ on a domain
$\Om\subsetneq\Rn$.
\begin{enumerate}
\item If $n\ge3$ and $1\le p\le(n+1)/2$, then
\begin{equation}\label{av2}
 \lambda\le\left(\frac{n-2}{p}\right)^p .
\end{equation}
On $\Om=\Rn\setminus\{0\}$ inequality \eqref{weightdef} holds with this
value of $\lambda$.
\item If $n=2$ and $1\le p\le2$, then $\lambda\le p^{-p}$. On every
convex domain $\Om\subsetneq\R^2$ inequality \eqref{weightdef} holds with this
value of $\lambda$.
\end{enumerate}
\end{cor}

\begin{proof}[Proof of Corollary~\ref{avcor}]
By interior mollification we may use compactly supported Lipschitz tests
in \eqref{weightdef}, since the weights are bounded above and below by
positive constants on compact subsets of $\Om$.

For $1\le p\le2$, test \eqref{weightdef} with $s=2$ and
$u=|v|^{2/p}$, $0\ne v\in\Ctest(\Om)$. H\"older's inequality gives
\[
 \lambda\int_\Om |v/d|^2\dx\le\int_\Om d^{p-2}|\nabla u|^p\dx
 \le \left(\frac2p\right)^p
 \left(\int_\Om|\nabla v|^2\dx\right)^{p/2}
 \left(\int_\Om |v/d|^2\dx\right)^{1-p/2}.
\]
Taking the infimum over $v$ and using Theorem~\ref{arbitrary} yields
$p\lambda^{1/p}\le2H(\Om)^{1/2}\le\max\{1,n-2\}$.
This proves the upper bound in (2), and in (1) for $p\le2$.
For $n\ge3$ and $2\le p\le(n+1)/2$ use $u=d^{(2-p)/p}v$. Then
$\int_\Om d^{-2}|u|^p\dx=\int_\Om |v/d|^p\dx$ and
\[
 d^{(p-2)/p}\nabla u=\nabla v-\frac{p-2}{p}\frac{v}{d}\nabla d .
\]
The triangle inequality and Theorem~\ref{univ} give
$p\lambda^{1/p}\le pH_p(\Om)^{1/p}+p-2\le n-2$,
since $n-p\ge p-1$.

Now let $\Om=\Rn\setminus\{0\}$, so $d(x)=|x|$. Integrating
$\operatorname{div}(x/|x|^2)=(n-2)/|x|^2$ against $|u|^p$ and applying
H\"older's inequality gives
\[
 (n-2)\int_\Om\frac{|u|^p}{|x|^2}\dx
 \le p\int_\Om\frac{|u|^{p-1}|\nabla u|}{|x|}\dx
 \le p\left(\int_\Om|x|^{p-2}|\nabla u|^p\dx\right)^{1/p}
      \left(\int_\Om\frac{|u|^p}{|x|^2}\dx\right)^{1-1/p}.
\]
For $p=1$ the first inequality is already the claim. This proves the
last assertion in (1). For convex domains in (2) see \cite[Theorem~2]{AS14} with $s=2$.
\end{proof}

\begin{rem}[Further cases of Problem~8 and related problems]\label{avweight}
For $p>(n+1)/2$ our argument does not settle Problem~8. In this range
the bound \eqref{av2} is known if $\Om$ has a boundary point which is
$S$-regular in the sense of \cite{AS14}, since then $\lambda\le p^{-p}$ by
\cite[Theorem~1]{AS14}. It also holds if $\Om$ contains shells
$\{r<|x-y|<R\}$ with $y\in\partial\Om$ and $R/r$ arbitrarily large, by the
rescaling of Avkhadiev \cite[Theorem~1]{A19}, \cite[pp.~95--97]{A26}.
Indeed, translate $y$ to the origin and divide by $\sqrt{rR}$. The
complement of the new domain contains the origin and has no other points
in $\{\sqrt{r/R}<|x|<\sqrt{R/r}\}$. As $R/r\to\infty$, the distances to
these complements converge to $|x|$ locally uniformly. Testing on
$\Rn\setminus\{0\}$ gives $\lambda\le(|n-s|/p)^p$ in \eqref{weightdef} for
all $p\ge1$ and $s\in\R$.

Problem~3 of \cite{A21} asks for the exact range of the strong constant
on simply connected proper planar domains, see also
\cite[p.~296]{A26}. Since a disc has constant $1/4$,
Theorem~\ref{arbitrary} shows that the upper endpoint of this range is
$1/4$. The geometric classification of nonconvex domains with
$H(\Om)=1/4$ is a separate problem \cite[Problems~2 and~9]{A21},
\cite[pp.~295 and~309]{A26}, which our results leave open. For $n\ge4$ the equality criterion
\eqref{qstrong} concerns the larger value $(n-2)^2/4$.
\end{rem}

\section{The endpoint inequality and the counterexamples}\label{sec:snow}

The main step is to recover an $L^1$ estimate from
\eqref{critweight} at a single exponent. The change of variables
below is related to the variable-radius smoothing used by Chu,
Miller, Walkington and Wang \cite[Section~3, Lemma~3.2]{CMWW}.
For $q=2$ the weights in \eqref{critweight} also arise, up to
constant factors, in the Cheeger--Buser comparison of Chu, Miller and
Walkington \cite[Theorem~1.7]{CMW} for the density $1/d$ and the radius
$d/2$. Their theorem concerns a spectral gap for
a density of finite mass. Here $1/d$ is never integrable on a
domain of finite volume. Otherwise the cutoffs \eqref{stripcut}
would converge to $\mathbf1_\Om$ in $L^1(\Rn)$ and satisfy
$\int_{\Rn}|\nabla\eta_t|\dx\le2\int_{\{t<d<2t\}}d^{-1}\dx\to0$.
Then $\mathbf1_\Om$ would have zero distributional gradient, which
is impossible.

We average a function $0\le f\le1$ over balls of radius $d/2$.
The average $\bar f$ satisfies $d|\nabla \bar f|\le2n$, so
$d^{q-1}|\nabla \bar f|^q\le(2n)^{q-1}|\nabla \bar f|$. This reduces
the weighted estimate for $\bar f$ to an $L^1$ estimate. We control
the difference $f-\bar f$ directly.

\begin{lem}\label{averaging}
If \eqref{critweight} holds for some $q>1$ and some $A>0$, then
\begin{equation}\label{avgclaim}
 \int_\Om\frac{|v|}{d}\dx
 \le \bigl(q\log 2+3(2n)^{q-1}A\bigr)\int_\Om|\nabla v|\dx
 \qquad(v\in\Ctest(\Om)).
\end{equation}
\end{lem}

\begin{proof}[Proof of Lemma~\ref{averaging}]
Let $0\le f\le1$ be a nonzero function in $\Ctest(\Om)$, extended
by zero. Write $B_1$ for the unit ball $B_1(0)$ and set
\[
 r(x)=\frac{d(x)}2,\qquad
 \bar f(x)=\frac1{|B_1|}\int_{B_1}f(x+r(x)z)\dd z.
\]
Recall that $d$ vanishes off $\Om$. For $|z|\le1$ and $0\le t\le1$,
the map $T_{t,z}(x)=x+tr(x)z$ is bi-Lipschitz onto $\Rn$.
Indeed, for each $y$ the equation $x=y-tr(x)z$ has a unique solution
by the contraction principle, since $r$ is $1/2$-Lipschitz. The map fixes the
complement of $\Om$ and hence takes $\Om$ onto itself. Almost everywhere,
\begin{equation}\label{mapjac}
 \|DT_{t,z}\|\le1+t/2,\qquad
 \det DT_{t,z}=1+t z\cdot\nabla r\ge1-t/2.
\end{equation}
The average $\bar f$ is Lipschitz and has compact support in $\Om$.
In fact, if $x+r(x)z\in\supp f$, then
$d(x)/2\le d(x+r(x)z)\le3d(x)/2$. Thus on $\supp \bar f$,
\[
 d(x)\ge\tfrac23\min_{\supp f} d>0,\qquad
 \dist(x,\supp f)\le d(x)/2\le\max_{\supp f} d.
\]

Since $T_{t,z}$ is injective, the area formula
\cite[Chapter~2, Theorem~3.3]{Simon} justifies both changes of variables
below. The chain rule, \eqref{mapjac} and $y=T_{1,z}(x)$ give
\begin{equation}\label{avggrad}
 \int_\Om |\nabla \bar f|\dx\le3\int_\Om |\nabla f|\dx .
\end{equation}
Integrating along the segment from $x$ to $x+r(x)z$ and using
$y=T_{t,z}(x)$ with \eqref{mapjac} gives
\begin{align}
 \int_\Om\frac{|f-\bar f|}{d}\dx
 &\le\frac1{2|B_1|}\int_{B_1}\int_0^1
       \int_\Om |\nabla f(T_{t,z}(x))|\dx\dd t\dd z\notag\\
 &\le\int_0^1\frac{\dd t}{2-t}\int_\Om|\nabla f|\dx
 = (\log 2)\int_\Om|\nabla f|\dx .\label{avgdiff}
\end{align}

We also need a pointwise bound on $d|\nabla \bar f|$. At a point of
differentiability of $r$ in $\Om$, write $\phi(z)=f(x+r(x)z)$.
Differentiating the average gives
\[
 r\nabla \bar f=\frac1{|B_1|}\int_{B_1}
 \big[\nabla\phi+(z\cdot\nabla\phi)\nabla r\big]\dd z.
\]
The divergence theorem gives
\[
 \int_{B_1}z\cdot\nabla\phi\dd z
 =\int_{\partial B_1}\phi\dd S-n|B_1| \bar f(x).
\]
Since $|\partial B_1|=n|B_1|$ and $\int_{\partial B_1}z\dd S=0$,
we obtain
\[
 r\nabla \bar f=\frac1{|B_1|}\int_{\partial B_1}
 \big[(\phi-1/2)z+(\phi-\bar f(x))\nabla r\big]\dd S.
\]
Now $|\phi-1/2|\le1/2$, $|\phi-\bar f(x)|\le1$ and $|\nabla r|\le1/2$.
It follows that $r|\nabla \bar f|\le n$, hence $d|\nabla \bar f|\le2n$.

By interior mollification we may use $\bar f$ in \eqref{critweight}.
Since $|f^q-\bar f^q|\le q|f-\bar f|$, \eqref{avggrad} and \eqref{avgdiff} give
\begin{align}
 \int_\Om\frac{f^q}{d}\dx
 &\le q\int_\Om\frac{|f-\bar f|}{d}\dx
       +A(2n)^{q-1}\int_\Om|\nabla \bar f|\dx\notag\\
 &\le \bigl(q\log 2+3(2n)^{q-1}A\bigr)\int_\Om|\nabla f|\dx .\label{avgpower}
\end{align}
Denote the coefficient in \eqref{avgpower} by $C$. For a smooth open set
$V\Subset\Om$ let $\operatorname{Per}(V)$ be the area of $\partial V$. Take
as $f$ mollifications of $\mathbf1_V$ with support in $\Om$. Mollification
does not increase the total variation, so
$\int|\nabla f|\dx\le\operatorname{Per}(V)$, and Fatou's lemma yields
\begin{equation}\label{perim}
 \int_V\frac{1}{d}\dx\le C\operatorname{Per}(V).
\end{equation}
Extend a real-valued $v\in\Ctest(\Om)$ by zero to $\Rn$. By Sard's theorem
\cite[Theorem~6.10]{Lee}, both $s$ and $-s$ are regular values of
$v$ for almost every $s>0$. For such $s$ the regular level set theorem
\cite[Corollary~5.14]{Lee} gives the smooth boundary
$\partial\{|v|>s\}=\{v=s\}\cup\{v=-s\}$.
Integrate \eqref{perim} in $s$ using
$|v|=\int_0^\infty\mathbf 1_{\{|v|>s\}}\dd s$.
The coarea formula \cite[Appendix~C.3, Theorem~5]{Ev} applied to $v$
with a smooth compactly supported weight equal to one near $\supp v$
then gives
\[
 \int_\Om\frac{|v|}{d}\dx
 \le C\int_0^\infty\operatorname{Per}(\{|v|>s\})\dd s
 =C\int_\Om|\nabla v|\dx .\qedhere
\]
\end{proof}

\begin{proof}[Proof of Theorem~\ref{endpoint}]
We first adapt the argument of Barbatis and Lamberti
\cite[Theorem~2 and Lemma~3]{BL} to the endpoint $p=1$.
By interior mollification, \eqref{endpointineq} extends to compactly supported
Lipschitz functions. For $p>1$ and $0\ne u\in\Ctest(\Om)$, use
$v=|u|^p d^{1-p}$ in \eqref{endpointineq}. The product rule and
H\"older's inequality yield
\[
 H_1(\Om)\int_\Om |u/d|^p\dx
 \le p\left(\int_\Om |u/d|^p\dx\right)^{1-1/p}
       \left(\int_\Om|\nabla u|^p\dx\right)^{1/p}
       +(p-1)\int_\Om |u/d|^p\dx .
\]
Dividing by $\int_\Om|u/d|^p\dx$ and taking the infimum gives
\begin{equation}\label{transfer}
 H_p(\Om)\ge\left(\frac{\bigl(H_1(\Om)-(p-1)\bigr)_+}{p}\right)^p.
\end{equation}
In particular, $H_p(\Om)>c_p$ whenever $2(p-1)<H_1(\Om)$. Moreover,
\eqref{transfer} gives $\liminf_{p\downarrow1}H_p(\Om)\ge H_1(\Om)$.
For the reverse bound fix a nonzero test function. Its quotient
converges to the $L^1$ quotient by dominated convergence since $d$
is bounded below on its support. Taking the infimum after the
limit superior proves \eqref{rightlimit}.

Lemma~\ref{averaging} shows that (1) implies (2).
Since $c_p/(p-1)=(p-1)^{p-1}/p^p\to1$, the limit
\eqref{rightlimit} gives the asserted asymptotic formula whenever
$H_1(\Om)>0$. In particular, (2) implies (3).

Finally, assume (3) and test the quotient in \eqref{strongp}
with $d^{1-1/p}g$, using interior mollification. The triangle
inequality gives
\[
 \left(H_p(\Om)^{1/p}-\frac{p-1}{p}\right)
 \left(\int_\Om\frac{|g|^p}{d}\dx\right)^{1/p}
 \le\left(\int_\Om d^{p-1}|\nabla g|^p\dx\right)^{1/p}.
\]
The coefficient on the left is positive, which proves (1) with $q=p$.
Once (2) holds, applying \eqref{endpointineq} to $|g|^q$ and
using H\"older's inequality gives \eqref{critweight} for every $q>1$
with $A=(q/H_1(\Om))^q$.
\end{proof}

\begin{proof}[Proof of Theorem~\ref{neg}]
The snowflake domain $K$ is uniform and its boundary is Ahlfors regular of
dimension $\log4/\log3$. By Koskela and Lehrb\"ack
\cite[Corollary~1.5 and the ensuing discussion]{KL}, for every $q>1$ the
inequality
\[
 \int_K |g|^q d^{\alpha-q}\dx
 \le A\int_K |\nabla g|^q d^\alpha\dx
 \qquad(g\in\Ctest(K))
\]
holds for some finite $A$ whenever
$\alpha<q-2+\log4/\log3$. For a nonlocal counterpart see
Dyda and V\"ah\"akangas \cite[Corollary~3]{DV}.
Since $\log4/\log3>1$, we may take $q=2$ and $\alpha=1$. This gives
\[
 \int_K \frac{|g|^2}{d}\dx\le A\int_K d|\nabla g|^2\dx .
\]
Estimate \eqref{avgclaim} with $n=q=2$ yields $H_1(K)\ge(2\log 2+12A)^{-1}>0$.
The limits now follow from Theorem~\ref{endpoint}. No estimate
uniform in $q$ as $q\downarrow1$ is needed.
\end{proof}

\begin{proof}[Proof of Corollary~\ref{examples}]
\emph{Bounded domains.}
Take $\Om_2=K$. For $n\ge3$ translate $K$ in the $(r,z)$-plane, where $r$ will be the
distance to the axis of rotation $\{r=0\}$, to
a domain $K'$ with $\overline{K'}\subset(a,b)\times\R$, where
$0<a<b$ and $(a/b)^{n-2}\ge1/2$. This is possible by moving the
strip away from the axis while keeping its width fixed. Put
\[
 \Om_n=\{(x',z)\in\R^{n-1}\times\R:(|x'|,z)\in K'\}.
\]
This bounded domain is homeomorphic to $K'\times\mathbb S^{n-2}$,
which is connected. For earlier comparisons of Hardy constants
under rotation see Shafigullin \cite[Theorem~1.4.1]{Sh14}
and Egorova \cite[Theorem~1]{Eg}.

Write $d_U$ for the distance to $\partial U$ in a domain $U$.
For $\omega\in\mathbb S^{n-2}$ and $(r,z)\in K'$ we have
$d_{\Om_n}(r\omega,z)=d_{K'}(r,z)$. Indeed, the projection
$(x',z)\mapsto(|x'|,z)$ is $1$-Lipschitz and a nearest point of
$\partial K'$ lifts to $\partial\Om_n$ along the same ray.
For $v\in\Ctest(\Om_n)$ apply \eqref{endpointineq} on $K'$ to
$(r,z)\mapsto v(r\omega,z)$. This function has compact support in
$K'$ and its gradient has length at most $|\nabla v(r\omega,z)|$.
Integrating in $\omega$ and using $a^{n-2}\le r^{n-2}\le b^{n-2}$
in the polar volume element gives
\begin{equation}\label{rotate}
 H_1(\Om_n)\ge (a/b)^{n-2}H_1(K)\ge \tfrac12 H_1(K).
\end{equation}

\smallskip
\noindent\emph{Exterior domains.}
For all $n\ge2$ the open set $\Rn\setminus\overline{\Om_n}$ is
connected and has boundary $\partial\Om_n$. For $n=2$ this follows
from the Jordan curve theorem. For $n\ge3$ each point off the axis
in this open set can be joined to the axis. In the plane, join its
projection to the axis by a path in $\R^2\setminus\overline{K'}$
and lift the path up to its first meeting with the axis, keeping
the angular direction fixed. The axis is connected, and every
boundary point is approached from the exterior by lifting planar
exterior points.

Let $U$ be a translate of $\Om_n$ containing the origin and put
$I(x)=x/|x|^2$. Then $D_n=I(U\setminus\{0\})$ is connected since
$n\ge2$. It is the complement of the closure of the bounded domain
$I(\Rn\setminus\overline U)\cup\{0\}$. Indeed, the exterior of
$\overline U$ contains the complement of a large ball and has
boundary $\partial U$. In particular, $\partial D_n=I(\partial U)$.

For $x\in U\setminus\{0\}$ and $z\in\partial U$, the identity $|I(x)-I(z)|=|x-z|/(|x||z|)$ gives
\begin{equation}\label{invdist}
 \frac{1}{d_{D_n}(I(x))}
 =\sup_{z\in\partial U}\frac{|x|\,|z|}{|x-z|}
 \le |x|+\frac{|x|^2}{d_U(x)},
\end{equation}
since $|z|\le|x-z|+|x|$. For $v\in\Ctest(D_n)$ put
$w(x)=|x|^{2-2n}v(I(x))$. Its support is compact in
$U\setminus\{0\}$, so $w$ extends by zero to a test in $U$.
Multiply \eqref{invdist} by $|w(x)|/|x|^2$ and integrate. The change of variables $y=I(x)$ with $|\det DI(x)|=|x|^{-2n}$ gives
\begin{equation}\label{invint}
 \int_{D_n}\frac{|v|}{d_{D_n}}\dd y
 \le \int_{D_n}\frac{|v|}{|y|}\dd y+\int_U\frac{|w|}{d_U}\dx .
\end{equation}
The factor $|x|^{2-2n}$ was chosen so that the term involving
$\nabla v$ has precisely the Jacobian of inversion. In fact,
$\|DI(x)\|=|x|^{-2}$ and the product rule gives
\[
 \int_U|\nabla w|\dx
 \le \int_{D_n}|\nabla v|\dd y
      +2(n-1)\int_{D_n}\frac{|v|}{|y|}\dd y
 \le 3\int_{D_n}|\nabla v|\dd y .
\]
Here we used the point Hardy inequality
\begin{equation}\label{radialone}
 (n-1)\int_{D_n}\frac{|v|}{|y|}\dd y\le\int_{D_n}|\nabla v|\dd y,
\end{equation}
obtained by integrating $\operatorname{div}(y/|y|)=(n-1)/|y|$
against $|v|$. Applying \eqref{radialone} and \eqref{endpointineq}
to the two terms in \eqref{invint}, respectively, gives
\begin{equation}\label{invfinal}
 \int_{D_n}\frac{|v|}{d_{D_n}}\dd y
 \le\left(\frac{1}{n-1}+\frac{3}{H_1(U)}\right)
       \int_{D_n}|\nabla v|\dd y .
\end{equation}

Since $H_1(U)=H_1(\Om_n)$, \eqref{rotate} and \eqref{invfinal} show that $H_1(\Om_n)$ and $H_1(D_n)$ are both bounded below by
$H_*=(1+6/H_1(K))^{-1}>0$, independently of $n$.
By \eqref{transfer}, for $1<p<1+H_*$,
\[
 \frac{\min\{H_p(\Om_n),H_p(D_n)\}}{c_p}
 \ge\left(\frac{H_*}{p-1}-1\right)^p .
\]
The right side tends to infinity as $p\downarrow1$ and exceeds
one for $1<p<1+H_*/2$.
\end{proof}

\begin{rem}[The weights $s\le1$ on bounded domains]\label{problem11}
Problem~11 of \cite{A21}, whose statement is not reproduced in
\cite[p.~313]{A26}, asks for a proof that on every bounded domain, for every
$p\ge1$ and $s\le1$, inequality \eqref{weightdef} holds only with
$\lambda=0$. This is true if $d^{-s}\in L^1(\Om)$, in particular for
$s\le0$. Indeed, the cutoffs \eqref{stripcut} satisfy, as $t\downarrow0$,
\[
 \int_\Om d^{p-s}|\nabla\eta_t|^p\dx
 \le2^p\int_{\{t<d<2t\}}d^{-s}\dx\to0,
 \qquad
 \int_\Om d^{-s}\eta_t^p\dx\to\int_\Om d^{-s}\dx\in(0,\infty).
\]

For $s=1$ the assertion fails for every $p\ge1$ in every dimension.
For $p=s=1$ inequality \eqref{weightdef} is \eqref{endpointineq}, and the last
step in the proof of Theorem~\ref{endpoint} gives \eqref{weightdef} with
$s=1$ and $\lambda=(H_1(\Om)/p)^p$ for every $p\ge1$. This is positive for the
bounded domains $\Om_n$ of Corollary~\ref{examples}. A similar lower bound for
$s=2$ in the plane is recorded in \cite[p.~301]{A26}. By
Theorem~\ref{endpoint}, if \eqref{weightdef} with $s=1$ holds with some
$\lambda>0$ for one $p\ge1$, then the same is true for every $p\ge1$.
In the plane and for $p>1$ the assertion also fails for some $s<1$. The
estimate of Koskela and Lehrb\"ack used in the proof of
Theorem~\ref{neg}, with $q=p$ and $\alpha=p-s$, gives \eqref{weightdef} on
$K$ with some $\lambda>0$ whenever $2-\log4/\log3<s\le1$.
\end{rem}

\appendix
\section{The planar capacity argument for \texorpdfstring{$1<p<3/2$}{1<p<3/2}}\label{app:plane}

Here we prove the capacity assertion used in the planar equality
case of Theorem~\ref{univ}. We use Castillon's Theorem~A \cite{C}. In the form
needed below, if a complete noncompact Riemannian surface $(S,g)$ satisfies
\[
 \int (|\nabla_g\phi|^2+a K_g\phi^2)\dd A_g\ge0
 \quad(\phi\in\Ctest(S)),\qquad a>1/4,
\]
it is conformally equivalent to the complex plane or the punctured
plane. Here $\nabla_g$, $K_g$ and $\dd A_g$ are the gradient, the Gaussian
curvature and the area element of $g$. The smooth approximation in the next lemma permits the use of
this theorem for distance functions on rough domains.

\begin{lem}\label{cast}
Let $\Om$ be a proper plane domain, $L=-\log d$, and assume that
for some $a>1/4$,
\begin{equation}\label{stability}
 \int_\Om|\nabla\phi|^2\dx
 \ge a\langle \Delta L,\phi^2\rangle\qquad(\phi\in\Ctest(\Om)),
\end{equation}
where $\langle\Delta L,\phi^2\rangle=-\int_\Om\nabla L\cdot\nabla(\phi^2)\dx$.
Then $\operatorname{Cap}_{1,2}(F)=0$.
\end{lem}

\begin{proof}[Proof of Lemma~\ref{cast}]
Suppose that $F$ has positive capacity. On every nonempty relatively
compact open $U\Subset\Om$ there is a constant $C_U$ such that
\begin{equation}\label{anchor}
 \|\phi\|_{L^4(U)}\le C_U \|\nabla\phi\|_{L^2(\Om)}
 \qquad(\phi\in\Ctest(\Om)).
\end{equation}
To prove \eqref{anchor}, suppose instead that there are
$\phi_j\in\Ctest(\Om)$ with
$\|\phi_j\|_{L^4(U)}=1$ and $\|\nabla\phi_j\|_{L^2(\Om)}\to0$.
Extend $\phi_j$ by zero to $\R^2$. On a ball $B$ containing $U$,
write $v_B=|B|^{-1}\int_B v\dx$. We use the planar Sobolev--Poincar\'e estimate
\begin{equation}\label{ballmean}
 \|v-v_B\|_{L^4(B)}\le C\|\nabla v\|_{L^2(B)}
 \qquad(v\in H^1(B)).
\end{equation}
This follows by applying the embedding $H^1(B)\hookrightarrow L^4(B)$
to $v-v_B$ and using Poincar\'e's inequality.

By \eqref{ballmean}, $\phi_j-(\phi_j)_B\to0$ in $L^4(B)$.
Restriction to $U$ gives $|(\phi_j)_B|\to |U|^{-1/4}$.
Pass to a subsequence on which the means converge to $c\ne0$.
Applying \eqref{ballmean} on any larger ball gives the same limit
for its means by restriction to $U$. Thus $\phi_j\to c$ in
$H^1_{\rm loc}(\R^2)$. Choose a compact $A\subset F$ of positive capacity and
$\psi\in\Ctest(\R^2)$ equal to one near $A$. Then
$\psi(1-\phi_j/c)$ equals one near $A$ and tends to zero in
$H^1(\R^2)$, contradicting the positive capacity of $A$.

Take a smooth locally finite partition of unity $\theta_i$
subordinate to a countable relatively compact cover $U_i$ of
$\Om$, with $\supp\theta_i\Subset U_i$. Given $\eps>0$, use local
mollification of the locally Lipschitz $L$ to choose smooth $L_i$
near $\supp\theta_i$ such that $e_i=\theta_i(L_i-L)$ satisfies
\[
 \|e_i\|_\infty\le2^{-i},\qquad
 \|\nabla e_i\|_4\le \eps 2^{-i}/C_{U_i},\qquad i\ge1.
\]
Then $\widetilde L=\sum_i\theta_i L_i$ is smooth,
$|\widetilde L-L|\le1$, and by \eqref{anchor}
\[
 |\langle\Delta(\widetilde L-L),\phi^2\rangle|
 \le 2\sum_i\|\nabla e_i\|_4\|\phi\|_{L^4(U_i)}\|\nabla\phi\|_2
 \le2\eps\|\nabla\phi\|_2^2 .
\]
Thus \eqref{stability} holds for $\widetilde L$ with coefficient
$a/(1+2a\eps)>1/4$ for sufficiently small $\eps$.

The metric $g=e^{2\widetilde L}|\mathrm{d}x|^2$ is complete. Its length is
comparable to $\int|\mathrm{d}x|/d$, which controls the variation of
$\log d$ along curves. A finite-length curve therefore stays at
positive distance from $F$ with $d$ bounded above, and has finite
Euclidean length. In dimension two the energy is conformally
invariant and $K_g\dd A_g=-\Delta\widetilde L\dx$. Castillon's
Theorem~A \cite{C} now applies. On either conformal model there are compactly
supported smooth functions equal to one on any prescribed compact
set with Dirichlet energies tending to zero. In the plane take an
outer logarithmic cutoff, and on the punctured plane take an inner
one as well. Pulling them back contradicts \eqref{anchor}.
\end{proof}

\medskip
\noindent\textbf{Use of AI}
\par\smallskip
\noindent AI tools were used to assist with the development and verification
of mathematical arguments and the preparation of the manuscript.
The main mathematical ideas were conceived by the author.
The author has independently verified all results and proofs
and takes full responsibility for the content of the manuscript.


\begin{thebibliography}{99}
\raggedright

\bibitem{An}
A.~Ancona.
On strong barriers and an inequality of Hardy for domains in $\Rn$.
\emph{J. London Math. Soc.} (2) \textbf{34} (1986), 274--290. \doi{10.1112/jlms/s2-34.2.274}.

\bibitem{A14}
F.~G.~Avkhadiev.
A geometric description of domains whose Hardy constant is equal to $1/4$.
\emph{Izv. Math.} \textbf{78} (2014), 855--876.
\doi{10.1070/IM2014v078n05ABEH002710}.

\bibitem{A17}
F.~G.~Avkhadiev.
The generalized Davies problem for polyharmonic operators.
\emph{Sib. Math. J.} \textbf{58} (2017), 932--942.

\bibitem{A19}
F.~G.~Avkhadiev.
On extremal domains for integral inequalities in the Euclidean space.
\emph{Russian Math. (Iz. VUZ)} \textbf{63} (2019), no.~6, 74--78.
\doi{10.3103/S1066369X19060082}.

\bibitem{A21}
F.~G.~Avkhadiev.
Selected results and open problems on Hardy--Rellich and
Poincar\'e--Friedrichs inequalities.
\emph{Anal. Math. Phys.} \textbf{11} (2021), no.~3, Paper No.~134, 20 pp.
\doi{10.1007/s13324-021-00568-3}.

\bibitem{A25}
F.~G.~Avkhadiev.
\emph{Lectures on Contemporary Problems of Mathematics}.
Kazan Federal University, Kazan, 2025. ISBN 978-5-9690-1325-4.
\href{https://dspace.kpfu.ru/xmlui/bitstream/handle/net/185149/Sov_pr_matem.pdf}{Kazan Federal University repository}.

\bibitem{A26}
F.~G.~Avkhadiev.
\emph{Hardy--Rellich Type Inequalities with Sharp Constants}.
Kazan Federal University, Kazan, 2026, 344 pp.
\href{https://shelly.kpfu.ru/e-ksu/docs/F_527803482/K_2_Avkhasiev.pdf\#page=294}{Chapter~7}.

\bibitem{AKN}
F.~G.~Avkhadiev, I.~R.~Kayumov and S.~R.~Nasyrov.
Extremal problems in geometric function theory.
\emph{Russian Math. Surveys} \textbf{78} (2023), 211--271.
\href{https://www.mathnet.ru/eng/rm10076}{Math-Net.Ru: rm10076}.

\bibitem{AS14}
F.~G.~Avkhadiev and I.~K.~Shafigullin.
Sharp estimates of Hardy constants for domains with special boundary properties.
\emph{Russian Math. (Iz. VUZ)} \textbf{58} (2014), no.~2, 58--61.
\doi{10.3103/S1066369X14020091}.

\bibitem{Bar}
G.~Barbatis.
The Hardy constant: a review.
In \emph{Modern Problems in PDEs and Applications}, Birkh\"auser, Cham,
2024, 3--11. \doi{10.1007/978-3-031-56732-2_1}.
\href{https://arxiv.org/abs/2311.08017}{arXiv:2311.08017}.

\bibitem{BFT}
G.~Barbatis, S.~Filippas and A.~Tertikas.
Refined geometric $L^p$ Hardy inequalities.
\emph{Commun. Contemp. Math.} \textbf{5} (2003), 869--881.

\bibitem{BL}
G.~Barbatis and P.~D.~Lamberti.
Monotonicity, continuity and differentiability results for the $L^p$ Hardy constant.
\emph{Israel J. Math.} \textbf{215} (2016), 1011--1024.
\doi{10.1007/s11856-016-1400-z}.

\bibitem{BT}
G.~Barbatis and A.~Tertikas.
On the Hardy constant of non-convex planar domains: the case of the quadrilateral.
\emph{J. Funct. Anal.} \textbf{266} (2014), 3701--3725.

\bibitem{BM}
H.~Brezis and M.~Marcus.
Hardy's inequalities revisited.
\emph{Ann. Scuola Norm. Sup. Pisa Cl. Sci.} (4) \textbf{25} (1997), 217--237.
\href{https://www.numdam.org/item/ASNSP_1997_4_25_1-2_217_0/}{Numdam}.

\bibitem{Bur}
D.~L. Burkholder.
Sharp inequalities for martingales and stochastic integrals.
\emph{Ast\'erisque} \textbf{157--158} (1988), 75--94.
\href{https://www.numdam.org/item/AST_1988__157-158__75_0/}{Numdam}.

\bibitem{C}
P.~Castillon.
An inverse spectral problem on surfaces.
\emph{Comment. Math. Helv.} \textbf{81} (2006), 271--286.
\doi{10.4171/CMH/52}.

\bibitem{CGI}
B.~Colbois, A.~Girouard and M.~Iversen.
Uniform stability of the Dirichlet spectrum for rough outer perturbations.
\emph{J. Spectr. Theory} \textbf{3} (2013), 575--599.
\doi{10.4171/JST/57}.

\bibitem{CMW}
T.~Chu, G.~L.~Miller and N.~J.~Walkington.
Spectral clustering on large datasets: when does it work?
Theory from continuous clustering and density Cheeger--Buser.
\href{https://arxiv.org/abs/2305.06541}{arXiv:2305.06541} (2023).

\bibitem{CMWW}
T.~Chu, G.~L.~Miller, N.~J.~Walkington and A.~L.~Wang.
Weighted Cheeger and Buser inequalities, with applications to
clustering and cutting probability densities.
\href{https://arxiv.org/abs/2004.09589}{arXiv:2004.09589} (2020).

\bibitem{DPD}
U.~Das, Y.~Pinchover and B.~Devyver.
On existence of minimizers for weighted $L^p$-Hardy inequalities on
$C^{1,\gamma}$-domains with compact boundary.
\emph{J. Spectr. Theory} \textbf{15} (2025), 1089--1138.
\doi{10.4171/JST/571}.

\bibitem{D93}
E.~B.~Davies.
Eigenvalue stability bounds via weighted Sobolev spaces.
\emph{Math. Z.} \textbf{214} (1993), 357--371.

\bibitem{D95}
E.~B.~Davies. The Hardy constant.
\emph{Quart. J. Math. Oxford Ser.} (2) \textbf{46} (1995), 417--431.
\doi{10.1093/qmath/46.4.417}.

\bibitem{D99}
E.~B.~Davies. A review of Hardy inequalities.
In \emph{The Maz'ya Anniversary Collection}, Vol.~2,
Oper. Theory Adv. Appl. \textbf{110}, Birkh\"auser, Basel, 1999, 55--67.
\href{https://arxiv.org/abs/math/9809159}{arXiv:math/9809159}.

\bibitem{D00}
E.~B.~Davies. Sharp boundary estimates for elliptic operators.
\emph{Math. Proc. Cambridge Philos. Soc.} \textbf{129} (2000), 165--178.
\doi{10.1017/S0305004100004400}.

\bibitem{DFP}
B.~Devyver, M.~Fraas and Y.~Pinchover.
Optimal Hardy weight for second-order elliptic operator: an answer to
a problem of Agmon.
\emph{J. Funct. Anal.} \textbf{266} (2014), 4422--4489.
\doi{10.1016/j.jfa.2014.01.017}.

\bibitem{DP}
B.~Devyver and Y.~Pinchover.
Optimal $L^p$ Hardy-type inequalities.
\emph{Ann. Inst. H. Poincar\'e C Anal. Non Lin\'eaire}
\textbf{33} (2016), 93--118. \doi{10.1016/j.anihpc.2014.08.005}.

\bibitem{DV}
B.~Dyda and A.~V.~V\"ah\"akangas.
A framework for fractional Hardy inequalities.
\emph{Ann. Acad. Sci. Fenn. Math.} \textbf{39} (2014), 675--689.
\doi{10.5186/aasfm.2014.3943}.

\bibitem{Eg}
M.~V.~Egorova.
Upper estimates of Hardy constants for generalized tori.
In \emph{Proceedings of the 2015 Student Conference of Kazan Federal
University}, Vol.~2, Kazan University Press, Kazan, 2015, 19--22.
\href{https://kpfu.ru/portal/docs/F_1801931207/Tom.2.Sbornik.statej.2015.pdf\#page=19}{Proceedings}.

\bibitem{Ev}
L.~C. Evans.
\emph{Partial Differential Equations}, second edition.
Graduate Studies in Mathematics, Vol.~19, American Mathematical Society,
Providence, RI, 2010.

\bibitem{HHL}
M.~Hoffmann-Ostenhof, T.~Hoffmann-Ostenhof and A.~Laptev.
A geometrical version of Hardy's inequality.
\emph{J. Funct. Anal.} \textbf{189} (2002), 539--548.

\bibitem{KL}
P.~Koskela and J.~Lehrb\"ack.
Weighted pointwise Hardy inequalities.
\emph{J. London Math. Soc.} (2) \textbf{79} (2009), 757--779.
\doi{10.1112/jlms/jdp013}.

\bibitem{LP}
P.~D.~Lamberti and Y.~Pinchover.
$L^p$ Hardy inequality on $C^{1,\gamma}$ domains.
\emph{Ann. Sc. Norm. Super. Pisa Cl. Sci.} (5) \textbf{19} (2019), 1135--1159. \doi{10.2422/2036-2145.201611_002}.

\bibitem{Lee}
J.~M. Lee.
\emph{Introduction to Smooth Manifolds}, second edition.
Graduate Texts in Mathematics, Vol.~218, Springer, New York, 2013.

\bibitem{Lind}
P.~Lindqvist.
\emph{Notes on the $p$-Laplace equation}.
University of Jyv\"askyl\"a, Department of Mathematics and Statistics,
Report 102, 2006. \href{https://lqvist.folk.ntnu.no/p-laplace.pdf}{Lecture notes}.

\bibitem{MMP}
M.~Marcus, V.~J.~Mizel and Y.~Pinchover.
On the best constant for Hardy's inequality in $\Rn$.
\emph{Trans. Amer. Math. Soc.} \textbf{350} (1998), 3237--3255.
\doi{10.1090/S0002-9947-98-02122-9}.

\bibitem{MS}
T.~Matskewich and P.~E.~Sobolevskii.
The best possible constant in generalized Hardy's inequality for convex domain in $\Rn$.
\emph{Nonlinear Anal.} \textbf{28} (1997), 1601--1610. \doi{10.1016/S0362-546X(96)00004-1}.

\bibitem{R21}
D.~W.~Robinson. The weighted Hardy constant.
\emph{J. Funct. Anal.} \textbf{281} (2021), no.~8, Paper No.~109143.
\doi{10.1016/j.jfa.2021.109143}.
\href{https://arxiv.org/abs/2103.07848}{arXiv:2103.07848}.

\bibitem{Sh14}
I.~K.~Shafigullin.
\emph{Estimates of Hardy constants for domains with special properties}.
Candidate of Sciences dissertation, Kazan Federal University, 2014, 104 pp. (in Russian).
\href{https://dspace.kpfu.ru/xmlui/handle/net/174122}{Dissertation abstract}.

\bibitem{Sh16}
I.~K.~Shafigullin.
The generalized Davies conjecture for domains in $n$-dimensional
space.
In \emph{Ufa International Mathematical Conference, Book of Abstracts},
RITS BashSU, Ufa, 2016, 192--193.
\href{https://matem.anrb.ru/sites/default/files/sbornik16.pdf\#page=192}{Theorem~1}.

\bibitem{Sh}
I.~K.~Shafigullin.
Lower bound for the Hardy constant for an arbitrary domain in $\Rn$.
\emph{Ufa Math. J.} \textbf{9} (2017), no.~2, 102--108.
\doi{10.13108/2017-9-2-102}.

\bibitem{Simon}
L.~Simon.
\emph{Introduction to Geometric Measure Theory}.
Stanford University, 2018.
\href{https://math.stanford.edu/~lms/ntu-gmt-text.pdf}{Lecture notes}.

\end{thebibliography}
\end{document}